\documentclass[12pt]{amsart}
\pdfoutput=1

\usepackage{amsmath, amssymb, amsthm, amsfonts, amscd}
\usepackage[margin=1in,marginparwidth=0.8in, marginparsep=0.1in]{geometry}

\input xy
\xyoption{all}

\usepackage{xcolor}
\usepackage[hidelinks]{hyperref}

\definecolor{egyptianblue}{rgb}{0.06,0.2,0.65}
\definecolor{caputmortuum}{rgb}{0.35,0.15,0.13}

\usepackage{graphicx}
\usepackage{float}

\usepackage{tikz-cd, tikz-3dplot}
\usetikzlibrary{patterns, knots, calc, math, arrows.meta, decorations, decorations.markings, shapes.misc}
\tikzset{anchorbase/.style={baseline={([yshift=-0.5ex]current bounding box.center)}}}
\tikzstyle directed=[postaction={decorate,decoration={markings,
    mark=at position #1 with {\arrow{>}}}}]
\tikzset{cross/.style={cross out, draw=black, minimum size=2*(#1-\pgflinewidth), inner sep=0pt, outer sep=0pt},
cross/.default={1pt}}
\tikzset{
    partial ellipse/.style args={#1:#2:#3}{
        insert path={+ (#1:#3) arc (#1:#2:#3)}
    }
}

\usepackage[shortlabels]{enumitem}
\usepackage{array}
\usepackage{wrapfig}
\usepackage{multirow}
\usepackage{tabularx}
\usepackage{tikz,lipsum,lmodern}
\usepackage[most]{tcolorbox}
\usepackage{mathtools}

\newtheorem{thm}{Theorem}[section]
\newtheorem{corollary}[thm]{Corollary}
\newtheorem{conjecture}[thm]{Conjecture}

\newtheorem{lemma}[thm]{Lemma}

\newtheorem{proposition}[thm]{Proposition}

\theoremstyle{definition}
\newtheorem{definition}[thm]{Definition}

\newtheorem{remark}[thm]{Remark}

\newtheorem{example}[thm]{Example}

\newtheorem{theorem}[thm]{Theorem}
\newtheorem{question}[thm]{Question}

\title{Dimensional reduction of Fueter sections}

\author{Saman Habibi Esfahani, Daniel A. Santiago Alvarez}
\date{\today}

\begin{document}

\begin{abstract}
Following Taubes's proposal to define new invariants of 3-manifolds by counting Fueter sections, we prove the following results on $M = \Sigma_g \times S^1$ with the product Riemannian metric, where $\Sigma_g$ is a closed Riemann surface of genus $g$.
\begin{enumerate}
    \item[(i)] We show that Fueter sections and $\mathbb{Z}_2$-harmonic 1-forms on $M$ are invariant under translation in the $S^1$-direction. This invariance reduces the Fueter equation to a Cauchy--Riemann type equation on $\Sigma_g$.

    \item[(ii)] Motivated by Donaldson and Segal's work on Calabi--Yau monopoles, we compute the space of Fueter sections of charge-$k$ monopole bundles over $M$ for every charge $k$ and genus. This generalizes earlier work on the charge-2 case \cite{esfahani2024fueter}.

    \item[(iii)] Motivated by the higher-charge compactness question in \cite[Section 6]{esfahani2024fueter}, we show that when $g \ge 2$, for every diverging sequence of Fueter sections in (ii), a rescaling of the real parts of the denominator roots in the rational map description of monopoles, after passing to a subsequence, converges in $C^\infty_{\mathrm{loc}}$ away from finitely many circles to a nonzero $k$-valued harmonic 1-form.
    
    \item[(iv)] Finally, we compute the space of Fueter sections of bundles over $M$ with Taub--NUT fibers.
\end{enumerate}
\end{abstract}

\maketitle

\tableofcontents

\section{Introduction}

The Fueter equation is a generalization of the Cauchy--Riemann type equations for sections, where the domain is an oriented Riemannian 3-manifold and the target is a bundle with hyperk\"ahler fibers. Variations of the Fueter equation appear in gauge theory, Floer theory, and calibrated geometry. Most relevant to our paper is Taubes's proposal to define new invariants of closed oriented 3-manifolds by counting Fueter sections of certain bundles \cite{taubes1999nonlinear}. Here is the main definition of our paper:

\begin{definition}[Fueter section]
    Let $(M,g)$ be a closed oriented Riemannian 3-manifold and $P \to M$ be either its oriented orthonormal frame bundle or its spin frame bundle of a chosen spin structure, with structure groups $G = SO(3)$ or $G = Spin(3)$, respectively. Let $X$ be a hyperk\"ahler manifold with a rotating isometric $G$-action, meaning the induced $G$-action on the 2-sphere family of complex structures is the standard rotation action on $S^2$, where in the spin case the action is defined through the double cover $Spin(3) \to SO(3)$. 
    
    Then there is an associated fiber bundle $\mathfrak{X} := P \times_{G} X$, which we call the hyperk\"ahler bundle. This bundle comes with the induced Levi-Civita connection $\nabla$ from the frame bundle. Furthermore, the rotating action induces a fiberwise isometry    
    \begin{align*}
        I: S(TM) \to S^2(\mathfrak{X}),
    \end{align*}
    where $S(TM)$ is the unit tangent bundle and $S^2(\mathfrak{X})_x$ is the 2-sphere of complex structures on the fiber $\mathfrak{X}_x$. A smooth section $f$ of $\mathfrak{X}$ is called a Fueter section if it satisfies the Fueter equation, meaning
    \begin{align*}
        \mathfrak{F}(f) := \sum_{i=1}^3 I(e_i) \nabla_{e_i} f = 0,
    \end{align*}
    for any local oriented orthonormal frame $(e_1,e_2,e_3)$ on $M$.

    Furthermore, we denote the space of Fueter sections of $\mathfrak{X} \to M$ by $\mathcal{F}(M,\mathfrak{X})$.
\end{definition}

\begin{remark}
    Fueter sections can be defined for more general hyperk\"ahler bundles than those constructed here from the frame bundles in our definition, for instance, see \cite[Definition 1.1]{walpuski2017compactness}. However, in this paper we are focused on this more restricted setup, which appears naturally in the questions that motivate this paper.
\end{remark}

\medskip
\noindent \textbf{Dimensional reduction.}
Identifying the space of Fueter sections of certain hyperk\"ahler bundles and its properties, for instance, if it is empty or not, or if it is compact or not, is an important problem in special holonomy, gauge theory, and calibrated geometry; however, in general this is a hard task. So it is a good idea to first look at simple examples, where one can hope to describe these spaces explicitly. In this paper, we consider the simplest class of examples, namely, the product Riemannian 3-manifolds of the form $M = \Sigma_g \times S^1$, where $\Sigma_g$ is a closed Riemann surface with genus $g$. In this product setup, the $SO(3)$-frame bundle is $S^1$-invariant. In the spin case, we restrict to the $S^1$-invariant case as well, i.e., the product of a spin structure on $\Sigma_g$ and the one induced by the standard framing of $S^1$. In Section \ref{Dimensional-Reduction-section}, we have:

\begin{theorem}\label{translation}
    Let $f \in \Gamma (\Sigma_g \times S^1, \mathfrak{X})$ be a Fueter section. Then $f$ is invariant under translations in the $S^1$-direction.
\end{theorem}

We will also see a similar translation-invariance result for the mapping tori of finite-order orientation-preserving isometries of $\Sigma_g$, equipped with the induced locally product metric.

This dimensionally reduces the problem from three to two dimensions. Let $e_3$ be the unit tangent vector field on $M$ pointing in the positive $S^1$-direction. For $G=SO(3)$ or $Spin(3)$, the product structure on $M$ picks out the circle subgroup $U(1) \subset G$ that fixes $e_3$. Let $P_{U(1)}$ be the oriented orthonormal frame bundle of $\Sigma_g$ in the $SO(3)$ case and the induced spin frame bundle of $\Sigma_g$ in the $Spin(3)$ case. Then, over each $\Sigma_g$ slice, we have $\mathfrak{X}|_{\Sigma_g} \cong P_{U(1)} \times_{U(1)} X \to \Sigma_g$. Define 
\begin{align*}
    \mathcal{M}(\Sigma_g,\mathfrak{X}|_{\Sigma_g}) := 
    \{
        f \in \Gamma (\Sigma_g, \mathfrak{X}|_{\Sigma_g}) \; | \; \bar{\partial}_{I(-e_3)} f = 0
    \},
\end{align*}
the space of $I(-e_3)$-holomorphic sections of $\mathfrak{X}|_{\Sigma_g}$ on $\Sigma_g$, or equivalently, the anti-holomorphic sections of $\mathfrak{X}|_{\Sigma_g}$ with respect to the complex structure $I(e_3)$.

\begin{corollary}\label{identification}
    There is a natural identification 
    \begin{align*}
        \mathcal{F}(\Sigma_g \times S^1, \mathfrak{X}) \cong 
        \mathcal{M}(\Sigma_g, \mathfrak{X}|_{\Sigma_g}).
    \end{align*}
\end{corollary}

\begin{proof}
    At any point on $M$, we can choose a local oriented orthonormal frame $(e_1,e_2)$ tangent to the $\Sigma_g$ slice and $e_3$ the fixed vector field in the positive $S^1$-direction. For any Fueter section $f$, by Theorem \ref{translation}, we have $\nabla_{e_3}f=0$, and therefore the Fueter equation reduces to 
    \begin{align*}
        I(e_1) \nabla_{e_1} f + I (e_2) \nabla_{e_2} f = 0 \Longrightarrow \nabla_{e_1} f - I(e_3) \nabla_{e_2} f = 0.       
    \end{align*}
    Hence, $f|_{\Sigma_g}$ is a $-I(e_3)$-holomorphic section on $\Sigma_g$. Conversely, the pullback of any $-I(e_3)$-holomorphic section satisfies the same equation on every slice $\Sigma_g \times \{x\}$ for all $x \in S^1$, and has zero derivative in the $S^1$-direction; therefore, it is a Fueter section on $M$.
\end{proof}

This dimensional reduction serves two purposes:
\begin{enumerate}
    \item In the product setup, it converts an a priori differential-geometric problem of identifying spaces of Fueter sections into an algebro-geometric one, which is often explicitly computable and provides a useful testing ground for existence and compactness questions. 

    \item Motivated by the Atiyah--Floer conjecture, we can consider a new Floer theory for 3-manifolds defined as a Lagrangian Floer theory: given a Heegaard splitting $M = M_1 \cup_{\Sigma_g} M_2$, the ambient symplectic space would be the space of (anti-)holomorphic sections over the Heegaard surface with the two Lagrangians defined as the asymptotic limits of Fueter sections on the interiors of $M_1$ and $M_2$ (with asymptotically cylindrical metrics). So $\mathcal{M}(\Sigma_g, \mathfrak{X}|_{\Sigma_g})$ appears here as the ambient symplectic space, although we don't study its symplectic structure in this paper. There is a proposed gauge-theoretic Floer theory generated by Fueter sections \cite{esfahani2023towards,esfahani2022monopoles}, and assuming both Floer theories can be defined, a Fueter variation of the Atiyah--Floer conjecture would ask if these two Floer homology groups agree. 
\end{enumerate}

\medskip
\noindent\textbf{Fueter sections of monopole bundles.} The main examples of hyperk\"ahler manifolds with rotating actions we consider in this paper are the moduli spaces of charge-$k$ monopoles on $\mathbb{R}^3$. These spaces have a rotating $SO(3)$-action. They are the most relevant examples related to Taubes's proposal for defining 3-manifold invariants. They are also part of the Donaldson--Segal program to define invariants of asymptotically cylindrical Calabi--Yau 3-folds using the monopole equations and their connections to counts of special Lagrangians weighted by counts of Fueter sections on them \cite{donaldson2009gauge,li2025large}.

Let $M_k^\circ$ and $\widetilde{M}_k^\circ$ denote the moduli space of centered $SU(2)$-monopoles with charge $k \ge 2$ on $\mathbb{R}^3$ and its universal cover, respectively, and let $\mathfrak{X}_k^\circ$ and $\mathfrak{Y}_k^\circ$ be their associated hyperk\"ahler bundles, respectively (see Subsection \ref{Monopole-Moduli-spaces}). From Corollary \ref{identification}, the spaces of Fueter sections $\mathcal{F}(\Sigma_g \times S^1, \mathfrak{X}_k^\circ)$ and $\mathcal{F}(\Sigma_g \times S^1, \mathfrak{Y}_k^\circ)$ are naturally identified with $\mathcal{M}(\Sigma_g,\mathfrak{X}_k^\circ|_{\Sigma_g})$ and $\mathcal{M}(\Sigma_g,\mathfrak{Y}_k^\circ|_{\Sigma_g})$, respectively. 

The following theorem, proved in Section \ref{hol-sec-mon}, generalizes the case $k=2$ in \cite[Section 3.1]{esfahani2024fueter}:

\begin{theorem}[Fueter sections of monopole bundles over $\Sigma_g \times S^1$]\label{holomorphic-monopole}
    The space $\mathcal{M}(\Sigma_g,\mathfrak{Y}_k^\circ|_{\Sigma_g})$ is biholomorphic to 
    \begin{enumerate}
        \item when $g=0$, the space $\mathbb{Z}_k \times \mathbb{C}^{(k-1)(k+1)}$;
        \item when $g=1$, the space $\widetilde{M}_k^\circ$;
        \item when $g \ge 2$, the space $\mathbb{Z}_k \times \mathbb{C}^{(g-1)(k^2-1)}$,
    \end{enumerate}
    where $\mathbb{Z}_k = \mathbb{Z}/k\mathbb{Z}$.
    
    The space $\mathcal{M}(\Sigma_g,\mathfrak{X}_k^\circ|_{\Sigma_g})$ is biholomorphic to 
    \begin{enumerate}
        \item when $g=0$, the space $\mathbb{C}^{(k-1)(k+1)}$;
        \item when $g=1$, the space $M_k^\circ$;
        \item when $g \ge 2$, the space $\mathbb{C}^{(g-1)(k^2-1)}$.
    \end{enumerate}
\end{theorem}

On a closed 3-manifold, the Fueter equation is elliptic and Fredholm with index zero. The fact that the spaces in Theorem \ref{holomorphic-monopole} are not 0-dimensional reflects our non-generic choice of geometric data, in particular, the product metric. 

\begin{remark}
    For each even $k$, there is an $SO(3)$-equivariant embedding $\psi: \widetilde{M}_2^\circ \to \widetilde{M}_k^\circ$ holomorphic with respect to $I,J$, and $K$ with totally geodesic image \cite{roger1996existence}. This induces injections $\mathcal{F}(M,\mathfrak{Y}_2^\circ) \hookrightarrow \mathcal{F}(M,\mathfrak{Y}_k^\circ)$ for every even $k \ge 2$ on any closed oriented 3-manifold $M$. There are other variations for odd $k$ and the centered monopole spaces, which we skip here.
\end{remark}

\begin{remark}
    In Theorem \ref{holomorphic-monopole}, we only show that the connected components of the spaces of (anti-)holomorphic sections are biholomorphic to $\mathbb{C}^m$ for some $m$ (when $g \neq 1$), and they are not necessarily symplectomorphic to the Euclidean model. To do Lagrangian Floer theory on these noncompact manifolds, one should study the symplectic structure more carefully, investigating if they are asymptotic to a simple model at infinity. 
\end{remark}

\medskip
\noindent\textbf{$\mathbb{Z}_2$-harmonic 1-forms.} $\mathbb{Z}_2$-harmonic 1-forms appear frequently in gauge theory (see Definition \ref{z2-def}). For instance, \cite[Theorem 1]{esfahani2024fueter} shows that if $f_k$ is a sequence of Fueter sections of the charge-2 monopole bundle over a closed oriented Riemannian 3-manifold $(M,g)$ with $\| f_k \|_{L^\infty} \to \infty$, then a renormalized sequence derived from $f_k$, after passing to a subsequence, converges to a nonzero $\mathbb{Z}_2$-harmonic 1-form $v$ on $M$ in the $W^{1,2}$-topology. 

So it's natural to ask if the same translation-invariance property holds for $\mathbb{Z}_2$-harmonic 1-forms.

\begin{theorem}\label{Z2-harmonic}
    On $\Sigma_g \times S^1$ with the product metric, every $\mathbb{Z}_2$-harmonic 1-form is invariant under translations in the $S^1$-direction. 
\end{theorem}

In the proof of Theorem \ref{Z2-harmonic}, in Section \ref{App-z2}, we use the fact that $\nabla v \in L^2(M \setminus Z)$. So one could ask if the same invariance in the $S^1$-direction holds for multivalued-harmonic 1-forms on $\Sigma_g \times S^1$  which are only required to be square-integrable on $M$ (see Definition \ref{z2-def}). Note that if Theorem \ref{Z2-harmonic} held for general multivalued-harmonic 1-forms, then over the product Riemannian 3-manifold $\mathbb{T}^3 = S^1_{x} \times S^1_{y} \times S^1_{z}$, any such form would be constant; however, that's not the case:

\begin{proposition}\label{mult}
    There is a multivalued-harmonic 1-form on the Riemannian 3-manifold $\mathbb{T}^3$ which is not translation invariant in any direction.
\end{proposition}

We prove this in Section \ref{App-z2} using Donaldson's existence result for harmonic sections of flat affine line bundles \cite[Section 4]{donaldson2021deformations}.

\begin{remark}
    On $\mathbb{R}^3$, even nondegenerate $\mathbb{Z}_2$-harmonic 1-forms can fail to be translation-invariant, as Yan's examples show \cite[Theorem 1.1]{yan2025construction}.
\end{remark}

\medskip
\noindent\textbf{Noncompactness for higher charges.}
Compactness is the essential question in the study of Fueter sections, in particular, in the direction of using them to define 3-manifold invariants. For a sequence of Fueter sections with uniformly bounded energy and images contained in a fixed compact subset of the bundle, there are two possible sources of noncompactness: bubbling-off of holomorphic spheres in the fibers of the bundle and formation of non-removable singularities \cite[Theorem 1.9]{walpuski2017compactness}. For noncompact bundles, a sequence of Fueter sections $(f_n)$ can also diverge to infinity, meaning that there is no compact subset $C \subset \mathfrak{X}$ such that $f_n(M) \subset C$ for all $n$. 

In the case of charge-2 monopole bundles, every sequence of Fueter sections with images in a fixed compact subset has a subsequence converging smoothly \cite[Theorem 1]{esfahani2023towards}. In fact, the uniform energy bound holds for Fueter sections with image in a bounded region of monopole bundles with any charge $k$, as in \cite[Lemma 3]{esfahani2024fueter}, although it is explicitly stated there for $k=2$; one can replace charge 2 by any charge $k \ge 2$ there and the argument holds. For higher charges, the bubbling is also ruled out in \cite[Theorem 6]{esfahani2023towards}. The formation of non-removable singularities remains open on general 3-manifolds, but an immediate corollary of the dimensional reduction is that we don't get non-removable singularities over product 3-manifolds $\Sigma_g \times S^1$, since, by Theorem \ref{translation}, the Fueter sections are pullbacks of holomorphic sections on $\Sigma_g$, and if the Fueter sections formed a non-removable singularity, then the corresponding holomorphic sections also would form such a singularity on $\Sigma_g$, and it is standard that such a phenomenon does not occur for finite-energy holomorphic sections. Therefore:

\begin{corollary}
    Let $M = \Sigma_g \times S^1$ be the product Riemannian manifold with the centered charge-$k$ monopole bundle $\mathfrak{X}_k^\circ \to M$. Let $(f_n)$ be a sequence of Fueter sections such that $f_n(M) \subset C$ for all $n$, for some compact subset $C \subset \mathfrak{X}_k^\circ$. Then the Fueter sections, after passing to a subsequence, converge in $C^\infty(M)$ to a smooth Fueter section.
\end{corollary}

Our product examples show that divergence to infinity can happen for Fueter sections of monopole bundles for every charge $k \ge 2$. For sequences diverging to infinity in a generic region of the bundle where charge-$k$ monopoles are well-separated into $k$ charge-1 monopoles, \cite[Section 6]{esfahani2024fueter} predicts the following:

\begin{conjecture}\label{Es-Li}
Let $k \ge 3$, and let $(f_n)$ be a sequence of Fueter sections of the centered charge-$k$ monopole bundle over $M$ diverging to infinity in a region of the bundle where charge-$k$ monopoles are  approximated by $k$ well-separated charge-1 monopoles. In this description, at each point $x \in M$, the centers of these charge-1 monopoles in $\mathbb{R}^3$ define an unordered $k$-tuple of elements of $T^*_xM$ with zero sum. Let $v_n$ denote the resulting $k$-valued 1-form on $M$. Then, after rescaling each $v_n$ to have $L^\infty$-norm 1, the sequence has a subsequence converging to a continuous $k$-valued 1-form $v$ on $M$. Whenever its $k$ values are distinct, $v$ is locally given by $k$ harmonic 1-forms.
\end{conjecture}

When $M = \Sigma_g \times S^1$ and $g \ge 2$, we prove an analogue of the conjecture for the denominator roots in Donaldson's rational map description of monopoles. 

Fix a Hermitian metric on the canonical line bundle $L = T^*\Sigma_g$. Let $f \in \mathcal{F}(M, \mathfrak{X}_k^\circ)$ be a Fueter section. At any point $p \in \Sigma_g$, we choose a local oriented orthonormal frame on $\Sigma_g$ near $p$. In this frame, the Donaldson--Hurtubise identification of monopoles and rational maps $M_k^\circ \cong R_k^\circ$ of Subsection \ref{Monopole-Moduli-spaces} represents the centered monopole $f(p,0)$ by a class of rational maps $[a(z)/b(z)]$ for polynomials $a(z) = \sum_{i=0}^{k-1}a_i z^i$ and $b(z) = z^k + \sum_{i=0}^{k-2}b_i z^i$, where the numerator is defined up to a scaling. Let $w_f(p)$ denote the unordered $k$-tuple in $L_p$ given in this frame by the roots of $\overline{b}(z) = 0$, counted with multiplicity. Let $v_f$ be the pullback of $\mathrm{Re}(w_f)$ to $M$. Each root in $w_f(p)$ lies in the canonical line $L_p$; therefore, its real part is a real-valued 1-form at $p$. Pulling back these $k$ real parts by the projection $\Sigma_g \times S^1 \to \Sigma_g$ results in a $k$-valued real 1-form $v_f$ on $M$.

For a sequence of Fueter sections $(f_n)$ of the monopole bundle, let $w_n := w_{f_n}$, $v_n := v_{f_n}$, and let $t_n$ be the maximum norm of the roots in $w_n$ over $\Sigma_g$. In Section \ref{divergence}, we prove the following:

\begin{theorem}\label{theorem-divergence}
    Let $(f_n)$ be a sequence of Fueter sections of $\mathfrak{X}_k^\circ \to M = \Sigma_g \times S^1$ with $k \ge 2$ and $g \ge 2$, diverging to infinity. Then, after passing to a subsequence, $t_n \to \infty$ and $w_n/t_n$ converges uniformly on $\Sigma_g$ to a $k$-valued 1-form $w_\infty$ with maximum norm one. There is a finite set $S \subset \Sigma_g$ such that at any point away from $S$ we can locally label the rescaled roots for all sufficiently large $n$ in the subsequence, so that each branch converges to a holomorphic 1-form in $C^{\infty}_{\mathrm{loc}}$.
    
    In particular, $v_n/t_n$ converges uniformly on $M$ to the pullback of $\mathrm{Re}(w_\infty)$. The limit is nonzero and away from $S \times S^1$, its local branches are harmonic and convergence is in $C^{\infty}_{\mathrm{loc}}$.
\end{theorem}

\medskip
\noindent\textbf{Taub-NUT.} There are other hyperk\"ahler manifolds with rotating actions. In particular, $\mathbb{R}^4$ and the Taub-NUT space have rotating $SU(2)$-actions, which we will consider in Section \ref{hol-sec-TN}. These spaces are important to us because of their connections to $G_2$-geometry. These are the simplest examples of a more general family, where one could consider Fueter sections of a 7-dimensional manifold with a $G_2$-structure equipped with a coassociative fibration with general Gibbons--Hawking fibers (in general there would be no $SU(2)$-symmetry anymore and some fibers can be singular), or even more ambitiously, the case of coassociative $K3$ fibrations.

Let $X$ denote the Taub--NUT space, and let $\kappa$ be a spin structure on $\Sigma_g$, i.e., a holomorphic line bundle with $\kappa^2 \cong L = T^*\Sigma_g$. Let $\mathfrak{X}$ be the hyperk\"ahler bundle over $\Sigma_g \times S^1$ associated to $\kappa$ and $X$. Our dimensional reduction identifies $\mathcal{F}(\Sigma_g \times S^1, \mathfrak{X})$ with $\mathcal{M}(\Sigma_g, \mathfrak{X}|_{\Sigma_g})$. By LeBrun's theorem \cite[Theorem 1]{lebrun1991complete}, Taub--NUT is biholomorphic to $\mathbb{C}^2$. Using this theorem, we reduce the problem of finding (anti-)holomorphic sections to the classical problem of finding harmonic spinors on $\Sigma_g$. The space of Fueter sections is given by the following theorem:

\begin{theorem}[$U(1)$-invariant Fueter sections of Taub--NUT bundles]\label{holomorphic-Taub-NUT}
    The space $\mathcal{M}(\Sigma_g, \mathfrak{X}|_{\Sigma_g})$ is biholomorphic to the space of harmonic spinors $H^0(\Sigma_g, \kappa) \oplus H^0(\Sigma_g,\kappa)$. In particular, it is biholomorphic to 
    \begin{enumerate}
        \item when $g=0$, a point; 
        \item when $g=1$, the space $\mathbb{C}^2$ if $\kappa$ is trivial, and a point otherwise;
        \item when $g \ge 2$, the space $\mathbb{C}^{2h^0(\kappa)}$, where $h^0(\kappa) = \dim H^0(\Sigma_g,\kappa)$.
    \end{enumerate}
\end{theorem}

\begin{question}
    Although Taub--NUT space is biholomorphic to $\mathbb{C}^2$, no diffeomorphism identifies their full hyperk\"ahler structures (one is flat while the other isn't). On $\Sigma_g \times S^1$, our dimensional reduction theorem results in the identification of the space of Fueter sections of the Taub--NUT bundle with the space of Fueter sections of the bundle with flat $\mathbb{C}^2$ fibers. But what about general (non-product) closed spin 3-manifolds? Suppose both bundles are constructed from the same spin structure. Is the space of Fueter sections of the Taub--NUT bundle still the same as the space of Fueter sections of the bundle with flat $\mathbb{C}^2$ fibers? 
\end{question}

Related to the question above, something to note is that the Fueter equation depends on the target only through the hypercomplex structure $(I,J,K)$ and not the full hyperk\"ahler structure (the fact that these complex structures are tamed with respect to some symplectic structure matters in the analysis and compactness theorems, but the definition of the Fueter equation does not require it). So one might ask if there is a diffeomorphism between Taub--NUT space and $\mathbb{C}^2$ that preserves the hypercomplex structure (but for sure not the metric). The answer is still negative:

\begin{theorem}\label{hypercomplex}
    There is no diffeomorphism between the Taub--NUT space and $\mathbb{C}^2$ that would take the triple of complex structures $(I,J,K)$ on the Taub--NUT space to the standard triple of $\mathbb{C}^2 = \mathbb{H}$.
\end{theorem}

Since the proof is very short, we include it here:

\begin{proof}
    This follows from a theorem of Obata \cite[Theorems 10.3 and 10.5]{obata1956affine} (more clearly stated in \cite[Theorem 6.1]{verbitsky2003hyperkahler}), which says that a hypercomplex manifold $X$ admits a unique torsion-free connection which preserves the hypercomplex structure, called the Obata connection. If there were such a diffeomorphism, since this map preserves the hypercomplex structure, it would also identify their corresponding Obata connections. On a hyperk\"ahler manifold, the Levi-Civita connection is torsion-free and preserves $(I,J,K)$, and since Obata's theorem says such a connection is unique, the Levi-Civita connection is the Obata connection on a hyperk\"ahler manifold. However, Taub--NUT is curved and $\mathbb{C}^2$ is not, so the corresponding connections cannot be identified, and therefore, such a diffeomorphism does not exist.
\end{proof}

\medskip
\noindent\textbf{Organization of the paper.}
In Section \ref{Dimensional-Reduction-section}, we prove Theorem \ref{translation} and the corresponding result for mapping tori of finite-order isometries, and state and prove the 4-dimensional version of this dimensional reduction theorem. In Section \ref{App-z2}, we prove Theorem \ref{Z2-harmonic} on the $U(1)$-invariance of $\mathbb{Z}_2$-harmonic 1-forms and Proposition \ref{mult} on the failure of this result for multivalued-harmonic 1-forms. In Section \ref{hol-sec-mon} we study $U(1)$-invariant Fueter sections of monopole bundles. Subsection \ref{Monopole-Moduli-spaces} reviews the definition and basic properties of moduli spaces of monopoles, in particular, descriptions in terms of rational maps. In Subsection \ref{sections}, we realize monopole bundles over a Riemann surface as fiber subbundles of complex vector bundles. In Subsections \ref{holomorphic-sections-universal} and \ref{holomorphic-sections-centered} we compute the section spaces of the covering and centered monopole bundles, respectively, which proves Theorem \ref{holomorphic-monopole}. In Section \ref{divergence}, we study how these Fueter sections diverge to infinity on $\Sigma_g \times S^1$ and prove Theorem \ref{theorem-divergence}. In Section \ref{hol-sec-TN}, we first review our setup of Taub--NUT bundles, and in Subsection \ref{Computing} we prove Theorem \ref{holomorphic-Taub-NUT}.

\medskip
\noindent\textbf{Acknowledgement.} The question considered here is motivated by the first-named author's joint work with Yang Li, whom we thank. We also thank Dylan Galt, Peter Kronheimer, and Cliff Taubes for discussions on related subjects. S.E. is supported by the Center of Mathematical Sciences and Applications (CMSA) at Harvard University. D.S. is supported by the Simons Collaboration on New Structures in Low-Dimensional Topology.

\medskip
\noindent\textbf{AI Tools.} We wrote the original draft, including the questions considered there and their solutions, without the use of AI. At the final stage, we used AI (GPT-6.1, GPT-6.2, and Fable 5.2) to review our arguments, check computations, and polish the draft. AI suggested simplifying the monopole embedding in our original proof (Proposition~\ref{Affine-Variety-M0}), a correction to Theorem~\ref{4D}, and simplifications of our arguments for Theorems~\ref{Z2-harmonic}, \ref{holomorphic-Taub-NUT}, and~\ref{hypercomplex}, which we applied. We also used AI to write Example~\ref{example}. Following this review, we added the sections on $\mathbb{Z}_2$-harmonic 1-forms and noncompactness for higher charges with some AI assistance. We take full responsibility for the paper.

\section{Dimensional reduction} \label{Dimensional-Reduction-section}

Here we prove Theorem \ref{translation}. Then we will see a version of dimensional reduction for mapping tori of orientation-preserving finite-order isometries of $\Sigma_g$. We finish this section with the 4-dimensional version of the $U(1)$-invariance theorem.

\begin{theorem}[Theorem \ref{translation}]
Let $f \in \Gamma(\Sigma_g \times S^1, \mathfrak{X})$ be a Fueter section. Then $f$ is translation-invariant in the $S^1$-direction.
\end{theorem}

\begin{proof} 
Let $e_3$ denote the unit vector field on $M$ in the $S^1$-direction, and let $K = I(e_3)$, which is a fixed complex structure on the fibers of the hyperk\"ahler bundle. The product Levi-Civita connection preserves $e_3$, and therefore, the induced connection on the hyperk\"ahler bundle preserves $K$. At any point $p \in M$, we can choose vectors $e_1, e_2$ tangent to the Riemann surface slice so that $(e_1, e_2, e_3)$ forms an orthonormal frame there, with $e_2 = j e_1$, where $j$ is the complex structure on $\Sigma_g$.

The real-valued functions $\left| \nabla_{e_1} f - I(e_3)\nabla_{e_2} f \right|^2$ and $\left|\nabla_{e_3} f\right|^2$ are independent of the choice of orthonormal frame $(e_1, j e_1)$, and therefore, are globally well-defined on $M$. We have the pointwise computation: 
\begin{align*}
-&\frac{1}{2} \left(
    \left| \nabla_{e_1} f - I(e_3) \nabla_{e_2} f \right|^2 +  \left| \nabla_{e_3} f\right|^2  \right)\\
& = -\frac{1}{2} ( -| \sum\nolimits_{i=1}^3  I(e_i) \nabla_{e_i} f |^2
   + \left| \nabla_{e_1} f - I(e_3) \nabla_{e_2} f \right|^2 + \left| \nabla_{e_3} f\right|^2  )\\
& = \langle \nabla_{e_1} f, I(e_2) \nabla_{e_3} f\rangle -
 \langle  \nabla_{e_2} f, I(e_1) \nabla_{e_3} f\rangle \\
 & = \omega_2 (\nabla_{e_3} f, \nabla_{e_1} f) +
 \omega_1(\nabla_{e_2} f, \nabla_{e_3} f) \\
 & = f^*\omega_2 ( e_3, e_1) + f^*\omega_1
 (e_2,  e_3),
\end{align*}
where in the last equality, we used the fact that $df(e_i)= \nabla_{e_i} f + \text{(horizontal part)}$, and $\omega_i$ vanishes on horizontal terms. Therefore,
\begin{align*}
     -\frac{1}{2} \left(
   \left| \nabla_{e_1} f - I(e_3) \nabla_{e_2} f \right|^2 +  \left| \nabla_{e_3} f\right|^2  \right) \mathrm{dvol}_M = f^* \omega_2 \wedge e_2^* + f^* \omega_1 \wedge e_1^*. 
\end{align*}
The symplectic forms $\omega_1,\omega_2,\omega_3$ on $X$ are exact; this is true for any hyperk\"ahler manifold with a rotating $SO(3)$ or $SU(2)$-action. More precisely, let $(\tau_1, \tau_2, \tau_3)$ be the orthonormal basis of $\mathfrak{so}(3)$, where $\tau_i$ is the infinitesimal rotation around the $i$-th axis. Furthermore, let $v_i$ be the vector field on $X$ generated by the infinitesimal action of $\tau_i$. We have 
\begin{align}\label{primitive}
      \alpha_i := \frac{1}{2}\left(\iota_{v_k}\omega_j - \iota_{v_j}\omega_k\right) \in \Omega^1(X), 
  \qquad
  \omega_i = d_X\alpha_i,
\end{align}
where $(i,j,k)$ are the cyclic permutations of $(1,2,3)$.

Recall that more generally, a connection on a fiber bundle $\pi: F \to B$, meaning a choice of horizontal subbundle $H \subset TF$ with $TF = V \oplus H$, where $V = \ker d\pi$, induces a bigrading $\Omega^*(F)=\bigoplus_{p,q\ge 0}\Omega^{p,q}(F)$,
where $\Omega^{p,q}$ consists of differential forms with $p$ horizontal and $q$ vertical covectors. With respect to this decomposition
\begin{align*}
d = d_{(0,1)} + d_{(1,0)} + d_{(2,-1)} : \Omega^{p,q} \to \Omega^{p,q+1} \oplus \Omega^{p+1,q} \oplus \Omega^{p+2,q-1}.
\end{align*}
For any form $\alpha \in \Omega^{p,q}$, horizontal $U_i \in \Gamma(H)$ and vertical $V_j \in \Gamma(V)$, with $\cdot^H$ and $\cdot^V$ denoting the projections of an element of $TF$ to the horizontal and vertical directions, respectively, the components of $d \alpha$ are given by
\begin{align*}
(d_{(0,1)}\alpha)(U_1,\dots,U_p; V_1,\dots,V_{q+1})
&= \sum_{i=1}^{q+1} (-1)^{p+i+1}
V_i \left(\alpha(U; \widehat{V}_i)\right) \\
& \quad + \sum_{1 \le i<j \le q+1} (-1)^{p+i+j}
\alpha(U; [V_i,V_j], \widehat{V}_i,\widehat{V}_j) \\
& \quad + \sum_{a=1}^p \sum_{j=1}^{q+1} (-1)^{p+a+j}
\alpha([U_{a},V_j]^H, \widehat{U}_{a}; \widehat{V}_j),
\\ 
(d_{(1,0)}\alpha)(U_1,\dots,U_{p+1}; V_1,\dots,V_q)
&= \sum_{a=1}^{p+1} (-1)^{a+1}
U_{a}\left(\alpha(\widehat{U}_{a}; V)\right) \\
& \quad + \sum_{1 \le a<b \le p+1} (-1)^{a+b}
\alpha([U_{a},U_{b}]^H, \widehat{U}_{a},\widehat{U}_{b}; V) \\
&\quad + \sum_{a=1}^{p+1} \sum_{j=1}^q (-1)^{a+j+1}
\alpha(\widehat{U}_{a}; [U_{a},V_j]^V, \widehat{V}_j),
\\ 
(d_{(2,-1)}\alpha)(U_1,\dots,U_{p+2}; V_1,\dots,V_{q-1})
&= \sum_{1 \le a<b \le p+2} (-1)^{p+a+b}
\alpha(\widehat{U}_{a},\widehat{U}_{b}; [U_{a},U_{b}]^V, V).
\end{align*}
In our case, using the Levi-Civita connection that is induced on $\mathfrak{X}$, the exterior derivative on differential forms on $\mathfrak{X}$ over the 3-manifold decomposes as
\begin{align*}
    d = d_{(0,1)} + d_{(1,0)} + d_{(2,-1)} : \Omega^{0,1}(\mathfrak{X}) \to \Omega^{0,2}(\mathfrak{X}) \oplus \Omega^{1,1}(\mathfrak{X}) \oplus \Omega^{2,0}(\mathfrak{X}),
\end{align*}
where $\Omega^{p,q}(\mathfrak{X})$ denotes forms with $p$ horizontal covectors, defined via the connection, and $q$ vertical covectors.

In this framework, we have $\omega_i = d_{(0,1)} \alpha_i$, where $d_{(0,1)}$ is the fiberwise derivative, and in particular, we don't generally have $\omega_i = d\alpha_i$ with respect to the full exterior derivative of the total space. Note that we can, without loss of generality, compute using a geodesic frame around any given point on $M$, so that $\nabla e_i = 0$ at the chosen point and $d_{(1,0)} \alpha_i = 0$ on the fiber above. We can then invariantly define a 3-form $ \sum_{i=1}^3 f^*\omega_i \wedge e_i^* $, which is independent of the choice of frame, and therefore, globally well-defined on $M$. Moreover, since the direction $e_3$ is globally defined, the 3-form $f^*\omega_3 \wedge e_3^*$, and therefore, also $ \sum_{i=1}^2 f^*\omega_i \wedge e_i^*$ are well-defined. 

We have
\begin{align*}
 f^* \omega_i \wedge e_i^* = f^* d_{(0,1)} \alpha_i \wedge e_i^*
=  d(f^* \alpha_i \wedge e_i^*)
  - f^* d_{(2,-1)} \alpha_i \wedge e_i^*.
\end{align*}

It remains to understand $f^* d_{(2,-1)} \alpha_i \wedge e_i^*$. The Riemannian curvature tensor is an $\mathfrak{so}(3)$-valued 2-form, where the $\mathfrak{so}(3)$, through the infinitesimal action on the hyperk\"ahler fibers, would define vertical vector fields on the hyperk\"ahler bundle, so we get a 2-form with values in the vertical tangent bundle, whose insertion into $\alpha_i$ gives the curvature term $d_{(2,-1)}\alpha_i$. The operator $d_{(2,-1)}$ acts algebraically on $\Omega^{0,1}$ by wedge product on the horizontal term and by contraction on the vertical term. Now the term $f^* d_{(2,-1)} \alpha_k \wedge e_k^*$ is a 3-form on $M$ obtained by contracting $\alpha_k$ with the vertical vector field induced by $\mathrm{Rm}_{i j}$ before pulling back by $f$. Denoting this contraction by $\mathrm{Rm}_{i j} \# \alpha_k$, we can write $f^* d_{(2,-1)} \alpha_k \wedge e_k^*$ as $f^*(\mathrm{Rm}_{i j} \# \alpha_k) \mathrm{dvol}_M$. Therefore, at the chosen point, \begin{align*} 
f^* \omega_i \wedge e_i^* = d \left( f^* \alpha_i \wedge e_i^* \right) - f^*(\mathrm{Rm}_{j k} \# \alpha_i)\,\mathrm{dvol}_M, 
\end{align*} 
where $(i,j,k)$ is a cyclic permutation of $(1,2,3)$.

The product connection is pulled back from $\Sigma_g$, and therefore, its curvature has no $e_3$-component, so $Rm_{2,3} = Rm_{3,1} = 0$. Therefore, integrating the energy formula, we get
\begin{align*} 
-\frac{1}{2} &\int_M \left( \left| \nabla_{e_1} f - I(e_3) \nabla_{e_2} f \right|^2 +  \left| \nabla_{e_3} f\right|^2  \right) \mathrm{dvol}_M \\&= \int_M f^* \omega_2 \wedge e_2^* + f^* \omega_1 \wedge e_1^* \\&=  \int_M d (f^* \alpha_2 \wedge e_2^* + f^* \alpha_1 \wedge e_1^*).
\end{align*}
Hence,
\begin{align*} 
&-\frac{1}{2} \int_M \left( \left| \nabla_{e_1} f - I(e_3) \nabla_{e_2} f \right|^2 +  \left| \nabla_{e_3} f\right|^2  \right) \mathrm{dvol}_M = 0, 
\end{align*}
which implies 
\begin{align*} 
\nabla_{e_1} f - I(e_3) \nabla_{e_2} f = 0 \quad \text{ and } \quad \nabla_{e_3} f = 0. 
\end{align*} 
\end{proof}

As stated earlier in the introduction, a similar theorem holds for $\mathbb{Z}_2$-harmonic 1-forms. The idea of the proof is similar; however, one has to modify the proof slightly, since $X$ is smooth here, whereas the target space of a $\mathbb{Z}_2$-harmonic 1-form as a section is not smooth. We prove this in Section \ref{App-z2}.

\begin{corollary}
Let $h$ be an orientation-preserving isometry of $\Sigma_g$ such that $h^m = id$, for some positive integer $m$. Let
\begin{align*}
M_h = (\Sigma_g \times \mathbb{R})/\left((x,t)\sim(h(x),t+1)\right),
\end{align*}
with the metric induced by the product metric. In the spin case, assume that $h$ preserves the chosen spin structure on $\Sigma_g$ and use a spin lift $\widehat{h}$ to define $\mathfrak{X}$.

Let $f \in \Gamma(M_h,\mathfrak{X})$ be a Fueter section. Then $f$ is invariant under translation in the $t$-direction. Restricting $f$ to the slice $\Sigma_g \times \{0\}$ gives the identification
\begin{align*}
\mathcal{F}(M_h,\mathfrak{X}) \cong \mathcal{M}(\Sigma_g,\mathfrak{X}|_{\Sigma_g})^h,
\end{align*}
where the superscript $h$ denotes the holomorphic sections fixed by the induced action of $h$, using $\widehat{h}$ in the spin case.
\end{corollary}

\begin{proof}
    In the spin case, $\widehat{h}^m = \pm id$, so after replacing $m$ by $2m$ if necessary, we have $\widehat{h}^m = id$. Since $h^m = id$, the mapping torus $M_h$ has an $m$-fold isometric cover $\Sigma_g \times (\mathbb{R}/ m \mathbb{Z})$, with the product spin structure in the spin case. The pull-back of $f$ to this cover is a Fueter section, so by Theorem \ref{translation}, it is independent of the coordinate $t$ and is determined by its restriction to the slice $\Sigma_g \times \{0\}$.

    Conversely, each section $s \in \mathcal{M}(\Sigma_g,\mathfrak{X}|_{\Sigma_g})$ pulls back to a Fueter section on the cover. Since the deck transformation is $(x,t)\mapsto(h(x),t+1)$, this pull-back descends to $M_h$ exactly when $s$ is fixed by the induced action of $h$.
\end{proof}

\medskip
\noindent\textbf{Fueter sections on 4-manifolds and dimensional reduction.} 

\begin{definition}
    Let $(Y,g)$ be a closed oriented Riemannian 4-manifold, and let $P_+$ be the $SO(3)$-frame bundle of $\Lambda^2_+ T^*Y$. Given $X$ a hyperk\"ahler manifold with a rotating $SO(3)$-action, we form the associated hyperk\"ahler bundle $\mathfrak{X} = P_+ \times_{SO(3)} X$, with the induced Levi-Civita connection. There is an induced identification between the unit self-dual forms and the sphere of complex structures on each fiber of the hyperk\"ahler bundle. In a local oriented orthonormal frame $(e_0,e_1,e_2,e_3)$, let $I_i=I((e^0\wedge e^i+e^j\wedge e^k)/\sqrt{2})$ for $(i,j,k)$ cyclic permutations of $(1,2,3)$. A section $f$ is Fueter if
    \begin{align*} 
    \nabla_{e_0}f = \sum_{i=1}^3 I_i\nabla_{e_i}f. 
    \end{align*}
\end{definition}

\begin{theorem}\label{4D}
Let $M$ be a closed oriented Riemannian 3-manifold and $Y = M\times S^1$ with the product metric and orientation $\mathrm{vol}_Y = dt\wedge\mathrm{vol}_M$. Then any Fueter section $f \in \Gamma(M \times S^1, \mathfrak{X})$ is translation-invariant in the $S^1$-direction.
\end{theorem}

Since the proof is very similar to the 3-dimensional case, we keep it very brief.

\begin{proof}
    Let $e_0$ denote the unit vector field in the positive $S^1$-direction. At any point on $Y$, for any local oriented orthonormal frame $(e_1, e_2, e_3)$ tangent to the $M$ slice and parallel at the point of computation, similar to the 3-dimensional case, we have $d_{(1,0)}\alpha_i=0$ and $de^j=de^k=0$. From the 4-dimensional Fueter equation we get the following energy identity
    \begin{align*} 
    \frac{1}{2}\left( \left|\sum_{i=1}^3 I_i\nabla_{e_i} f\right|^2 +|\nabla_{e_0} f|^2\right) \mathrm{dvol}_Y = - \sum_{\mathrm{cyc}} f^*\omega_i\wedge e^j\wedge e^k. 
    \end{align*}
    Let $\alpha_i$ be the 1-forms defined in Equation \ref{primitive}. The sum $\sum_{\mathrm{cyc}}f^*\alpha_i\wedge e^j\wedge e^k$ is globally well-defined. Since the connection is pulled back from $M$, its curvature has no component in the $e_0$-direction, and therefore, $\mathrm{Rm}_{0,i}=0$ for all $i$. Integrating the energy identity over $Y$ and applying Stokes's theorem, we get
    \begin{align*} 
    \frac{1}{2}\int_Y\left( \left|\sum_{i=1}^3 I_i\nabla_{e_i} f\right|^2 +|\nabla_{e_0} f|^2\right) \mathrm{dvol}_Y = 0. 
    \end{align*}
    Therefore, $\nabla_{e_0} f = 0$, which means $f$ is translation-invariant in the $S^1$-direction.
\end{proof}

\section{$\mathbb{Z}_2$-harmonic 1-forms on product 3-manifolds}\label{App-z2}

We start with the definition of multivalued and $\mathbb{Z}_2$-harmonic 1-forms. We will devote the rest of this section to proving Theorem \ref{Z2-harmonic} and Proposition \ref{mult}.

\begin{definition}\label{z2-def} 
Let $(M,g)$ be a closed Riemannian $3$-manifold. 
\begin{enumerate} 
\item[(i)] Let $\Sigma \subset M$ be a closed oriented codimension-$2$ submanifold, possibly empty, and let $\ell$ be a flat Euclidean line bundle over $M \setminus \Sigma$ with monodromy $-1$ around every meridian of $\Sigma$. We call a smooth section $v$ of $T^*M \otimes \ell$ over $M \setminus \Sigma$ a multivalued-harmonic 1-form if $d_\ell v = d_\ell^*v = 0$ and 
\begin{align*} 
\int_{M \setminus \Sigma} |v|^2 \mathrm{dvol}_g < \infty. 
\end{align*} 
\item[(ii)] Let $v$ be a H\"older continuous section of $T^*M/\mathbb{Z}_2$ on $M$, and let $Z = v^{-1}(0)$. We call $v$ a $\mathbb{Z}_2$-harmonic 1-form if it locally admits a smooth lift $\tilde{v}$ on $M \setminus Z$ such that 
\begin{align*}
    d \tilde{v} = 0 = d^* \tilde{v},
\end{align*}
and 
\begin{align*} 
\int_{M \setminus Z} |\nabla v|^2 \mathrm{dvol}_g < \infty. 
\end{align*} 
\end{enumerate} 
\end{definition}

\begin{theorem}[Theorem \ref{Z2-harmonic}]\label{z2}
    Let $v$ be a $\mathbb{Z}_2$-harmonic 1-form on the product Riemannian 3-manifold $M = \Sigma_g \times S^1$, with zero locus $Z$. Then $v$ is translation-invariant in the $S^1$-direction.
\end{theorem}

We will use the following lemma to prove Theorem \ref{z2}, where we need to apply Stokes's theorem across the zero locus of $v$. We postpone the proof of the lemma until after the proof of Theorem \ref{z2}.

\begin{lemma}\label{capacity}
    Let $Z$ be a closed subset of a closed Riemannian 3-manifold $(M,g)$ with $\mathcal{H}^1_g(Z) < \infty$, where $\mathcal{H}^1_g$ denotes the 1-dimensional Hausdorff measure induced by $g$. For every open neighborhood $O$ of $Z$ and every $\epsilon > 0$, there is a smooth function $\eta : M \to [0,1]$ supported in $O$, equal to 1 on a smaller neighborhood of $Z$, which satisfies $\| \eta \|_{W^{1,2}(M,g)} < \epsilon$.
\end{lemma}

\begin{proof}[Proof of Theorem \ref{z2}]
    The result is immediate if $v \equiv 0$, so suppose $v \not \equiv 0$. Let $U = M \setminus Z$. We start by constructing a Fueter section on $U$ from $v$. Let $X = (\mathbb{R}^3 \times S^1)/\mathbb{Z}_2$, where the $\mathbb{Z}_2$-action is the standard one: $(x, \theta) \mapsto (-x, -\theta)$. The $\mathbb{Z}_2$-action preserves the forms
    \begin{align*}
    \omega_i = dx_i \wedge d\theta + dx_j \wedge dx_k,    
    \end{align*}
    for $(i,j,k)$ cyclic permutations of $(1,2,3)$, and therefore, they descend to forms on the quotient space $X$.
    
    The standard $SO(3)$-action on $\mathbb{R}^3$ extends to $\mathbb{R}^3 \times S^1$ by acting trivially on the $S^1$-factor. This $SO(3)$-action commutes with the $\mathbb{Z}_2$-action, and therefore, it defines a rotating action on $X$. The associated bundle over $U$ is $\mathfrak{X} := (T^*U \times S^1)/\mathbb{Z}_2$. For each $p \in U$, we define $f(p) = [a,0]$, where $a \in T_p^*M$ satisfies $v(p) = [a]$. This is well defined since $[a,0]=[-a,0]$. The Fueter equation for $f$ is equivalent to $d \tilde{v} = 0$ and $d^*\tilde{v} = 0$, for any smooth local lift $\tilde{v}$, and therefore, $f$ is Fueter on $U$.

    Let $e_3$ be the unit vector field on $M$ in the $S^1$-direction, and let $(e_1, e_2)$ be a local oriented orthonormal frame tangent to $\Sigma_g$. As in the proof of Theorem \ref{translation}, pointwise on $U$ we have
    \begin{align*}
        -\frac{1}{2} 
        \left(
        \left|
        \nabla_{e_1}f - I(e_3) \nabla_{e_2}f
        \right|^2
        +
        \left|
        \nabla_{e_3} f \right|^2 
        \right) \mathrm{dvol}_M 
        =
        f^* \omega_1 \wedge e_1^* 
        +
        f^* \omega_2 \wedge e_2^*.
    \end{align*}
    On $\mathbb{R}^3 \times S^1$, we have the primitives 
    \begin{align*}
        \alpha_i = 
        x_i d\theta + \frac{1}{2} (x_j dx_k - x_k dx_j), \qquad d \alpha_i = \omega_i.
    \end{align*}
    Since these forms are $\mathbb{Z}_2$-invariant, they descend to forms on $X$. Using the connection, we regard $\alpha_i$ as vertical forms. Since $\alpha_i$ rotate with the frame,
    \begin{align*}
        \beta = f^*\alpha_1 \wedge e_1^* 
        +
        f^*\alpha_2 \wedge e_2^*
    \end{align*}
    is independent of the chosen oriented orthonormal frame $(e_1, e_2)$ on $\Sigma_g$ and defines a smooth 2-form on $U$. Since $\mathrm{Rm}_{2,3} = \mathrm{Rm}_{3,1} = 0$, the same calculation as in the proof of Theorem \ref{translation} shows over $U$ we have  \begin{align}\label{z2-energy}
        d \beta = f^*\omega_1 \wedge e_1^* 
        +
        f^*\omega_2 \wedge e_2^* = 
        -\frac{1}{2} 
        \left(
        \left|
        \nabla_{e_1}f - I(e_3) \nabla_{e_2}f
        \right|^2
        +
        \left|
        \nabla_{e_3} f \right|^2 
        \right) \mathrm{dvol}_M.
    \end{align}
    Therefore, it is enough to prove $\int_U d \beta = 0$. 

    By \cite{zhang2017rectifiability}, $Z$ has finite 1-dimensional Hausdorff measure. If $Z = \varnothing$, then $\beta$ is smooth on all of $M$; therefore, by Stokes's theorem $\int_M d\beta = 0$. Now suppose $Z \neq \varnothing$. To prove $\int_U d \beta = 0$, we apply Lemma \ref{capacity}. For each $n \ge 1$, let $\epsilon_n = 1/n$, and
    \begin{align*}
        O_n := \{ 
            p \in M \; | \; \mathrm{dist} (p,Z) < 1/n
        \}.
    \end{align*}
    The lemma gives smooth functions $\eta_n : M \to [0,1]$ supported in $O_n$, equal to 1 near $Z$, with $\| \eta_n \|_{W^{1,2}(M)} < 1/n$. Let $\chi_n = 1 - \eta_n$. Then $\chi_n$ vanishes near $Z$ and $\| d \chi_n \|_{L^2(M)} < 1/n$. Moreover, each $p \in U$ has positive distance from $Z$; therefore, for sufficiently large $n$, we have $p \notin O_n$ and $\chi_n (p) = 1$. 

    Each form $\chi_n \beta$ extends smoothly across $Z$. By Stokes's theorem  
    \begin{align*}
        0 = \int_M d(\chi_n \beta) 
        = \int_U d\chi_n \wedge \beta + \int_U \chi_n d\beta.
    \end{align*}
    For the first integral we have 
    \begin{align*}
    \left| 
    \int_U 
    d\chi_n \wedge \beta 
    \right|
    \leq
    \| d\chi_n \|_{L^2(M)}
    \| \beta \|_{L^2(U)} \leq \frac{1}{n} \| \beta \|_{L^2(U)},
    \end{align*}
    which would go to zero provided $\beta \in L^2(U)$. To show this, we need to estimate the two forms $f^*\alpha_i$. Fix a point $p \in U$ and choose a smooth local lift $\widetilde{V}$ of $v$ near $p$. Then, $f = [(\widetilde{V},0)]$. For $Y \in T_pM$, we have 
    \begin{align*}
        (f^* \alpha_i)_p(Y) = 
        (\alpha_i)_{f(p)} (df_p(Y)).
    \end{align*}
    Since $\alpha_i$ vanishes on horizontal vectors, only the vertical component of $df_p(Y)$ contributes. Using the chosen lift, this component is $(\nabla_Y \widetilde{V}, 0)$, since the circle component is constant. Thus $x_i d\theta$ does not contribute. Evaluating the remaining term $\frac{1}{2}(x_j dx_k - x_k dx_j)$ at $(\widetilde{V}(p), 0)$ on $(\nabla_Y \widetilde{V},0)$ gives
    \begin{align*}
        (f^* \alpha_i)_p(Y) = 
        \frac{1}{2}
        \left(
            \widetilde{V}_p (e_j)( \nabla_Y \widetilde{V})(e_k) - 
            \widetilde{V}_p (e_k)( \nabla_Y \widetilde{V})(e_j)
        \right).
    \end{align*}
    By Cauchy-Schwarz, 
    \begin{align*}
        \| 
            (f^* \alpha_i)_p(Y) 
        \|
        \leq 
        \frac{1}{2} |\widetilde{V}(p) | |\nabla_Y \widetilde{V}|.
    \end{align*}
    Taking the supremum over unit vectors $Y$ gives 
    $\| f^* \alpha_i \| \leq \frac{1}{2} |v| |\nabla v|$. Since $e_1^*$ and $e_2^*$ are unit covectors, the definition of $\beta$ now gives 
    \begin{align*}
        |\beta| \leq |f^* \alpha_1| + |f^* \alpha_2| \leq |v| |\nabla v|. 
    \end{align*}
    By continuity of $|v|$ and compactness of $M$, $|v|$ is bounded, and by the definition of a $\mathbb{Z}_2$-harmonic 1-form, we have $|\nabla v| \in L^2(U)$, and therefore, $\beta \in L^2(U)$. This shows the mentioned integral goes to zero, and therefore, 
    \begin{align*}
        \lim_{n \to \infty} \int_U \chi_n d\beta = 0.
    \end{align*}

    It remains to show $\int_U d\beta = \lim_{n \to \infty} \int_U \chi_n d\beta$. This follows from the dominated convergence theorem for $\chi_n d\beta$. To apply this we need $d\beta \in L^1(U)$. Using the energy identity \ref{z2-energy},
    \begin{align*}
        |d\beta| \leq \sum_{i=1}^3 |\nabla_{e_i} f|^2 = |\nabla f|^2,
    \end{align*}
    and therefore, 
    \begin{align*}
        \int_U |d \beta| \mathrm{dvol}_M \leq \int_U |\nabla v|^2 \mathrm{dvol}_M < \infty.
    \end{align*}
    Now, the energy identity \ref{z2-energy} implies $\nabla_{e_3} f = 0$ everywhere on $U$. The $S^1$-invariance over $U$ implies the zero locus has to be $S^1$-invariant as well, which implies $v$ is invariant in the $S^1$-direction all over $M$.
\end{proof}

\begin{proof}[Proof of Lemma \ref{capacity}]
    If $Z = \varnothing$, take $\eta = 0$. Otherwise, for each point $p \in Z$, we choose a coordinate map $\varphi_p : W_p \to \mathbb{R}^3$, where $W_p$ is an open neighborhood of $p$ inside $O$, with $\varphi_p(p) = 0$. By rescaling, we can assume that $\overline{B}_2 \subset \varphi_p(W_p)$. The sets $\varphi_p^{-1}(B_1)$ for all $p \in Z$ cover $Z$. Since $Z$ is compact, finitely many of them would cover $Z$ as well, say for points $p_1, \ldots, p_N$, with corresponding coordinate maps $\varphi_{p_1}, \ldots, \varphi_{p_N}$. For each $i$, let 
    \begin{align*}
        K_i = 
        \varphi_{p_i} (Z \cap \varphi_{p_i}^{-1}(\overline{B}_1)). 
    \end{align*}
    Then each $K_i$ is a compact subset of $B_2$ with $\mathcal{H}^1(K_i) < \infty$ since $\mathcal{H}^1_g(Z) < \infty$ and $\varphi_{p_i}$ is locally Lipschitz. 

    For a compact set $K \subset B_2$, its 2-capacity relative to $B_2$ is defined by 
    \begin{align*}
        \mathrm{cap}_2(K, B_2) := \inf \{ 
        \int_{B_2} |du|^2 \; | \; u \in C^{\infty}_{c}(B_2), \; 0 \leq u \leq 1, \quad u = 1 \text{ on a neighborhood of } K
        \}.
    \end{align*}
    By \cite[Theorem 2.6 (a)]{comi2020locally}, for $n=3$ and $p=2$, we have $\mathrm{cap}_2(K_i, B_2) = 0$. Therefore, we can choose $u_i \in C^{\infty}_c(B_2)$ with $0 \leq u_i \leq 1$, equal to 1 near $K_i$ and with $\|du_i\|_{L^2(B_2)}$ arbitrarily small. 

    Now define $\eta_i = u_i \circ \varphi_{p_i}$ on $\varphi_{p_i}^{-1}(B_2)$ and extend it by zero to $M$. Note that this extension is smooth. On $\varphi_{p_i}^{-1}(\overline{B}_2)$, the metric $g$ is uniformly comparable to the Euclidean metric in these coordinates. This comparison and the Poincar\'e inequality on $B_2$ imply
    \begin{align*}
        \| \eta_i \|_{W^{1,2}(M,g)}
        \leq 
        C_i \|u_i\|_{W^{1,2}(B_2)} 
        \leq 
        C_i' \|du_i\|_{L^2(B_2)},
    \end{align*}
    where the constants $C_i, C_i'$ are independent of $u_i$. We choose each $u_i$ so that $\| \eta_i \|_{W^{1,2}(M,g)} < \epsilon/N$. 

    Finally, we define 
    \begin{align*}
        \eta = 1 - \prod_{i=1}^N(1-\eta_i).
    \end{align*}
    Then $\eta$ is smooth on $M$, takes values in $[0,1]$, and is supported in $O$. Every point of $Z$ is in $\varphi_{p_i}^{-1}(B_1)$ for some $p_i$, so the corresponding $\eta_i = 1$ near that point, and therefore, $\eta = 1$ on a neighborhood of $Z$. Since $\eta \leq \sum_{i=1}^N \eta_i$ and $|d\eta| \leq \sum_{i=1}^N |d\eta_i|$, we get
    \begin{align*}
        \| \eta \|_{W^{1,2}(M,g)}
        \leq
        \sum_{i=1}^N 
        \| \eta_i \|_{W^{1,2}(M,g)} < \epsilon.
    \end{align*}
\end{proof}

\begin{proposition}[Proposition \ref{mult}]\label{Example-z2}
On the flat product $\mathbb{T}^3=(\mathbb{R}/\mathbb{Z})^3$, there is a nonzero multivalued-harmonic 1-form which is square-integrable near its branching set and is not translation-invariant in any nonzero direction.
\end{proposition}

\begin{proof}
Choose a small Euclidean ball $B \subset \mathbb{T}^3$, and let $K$ be a round circle in the interior of $B$. We construct a multivalued-harmonic 1-form with branching set $K$. The reason for choosing a round circle is that no nonzero constant vector is tangent to it at every point.

Let $U = \mathbb{T}^3 \setminus K$. Since $K$ is an unknot in $B$, we have $\pi_1(B\setminus K) \cong \mathbb{Z}$, generated by a meridian $\mu$ of $K$. The boundary of $B$ is simply connected, so by van Kampen's theorem, we have
\begin{align*}
\pi_1(U) \cong \mathbb{Z}^3 * \langle \mu \rangle.
\end{align*}
Let $\gamma_1,\gamma_2,\gamma_3$ be the coordinate generators of the $\mathbb{Z}^3$ factor. We define a representation $\rho: \pi_1(U) \to \mathrm{Isom}(\mathbb{R})$ by
\begin{align*}
\rho(\gamma_1)(s) = s+1, \qquad
\rho(\gamma_2)(s) = \rho(\gamma_3)(s) = s, \qquad
\rho(\mu)(s)=-s.
\end{align*}
Let $E$ be the flat affine line bundle over $U$ defined by $\rho$, and let $\ell$ be the flat real line bundle defined by its linear part. Thus $\ell$ has monodromy $-1$ around $K$. Also, $E$ has no parallel section, since the translation $s\mapsto s+1$ has no fixed point.

By Donaldson's existence result for harmonic sections of flat affine line bundles \cite[\S4]{donaldson2021deformations}, $E$ admits a harmonic section $\phi$ with $d\phi \in L^2(U)$ for the given flat metric. Let $v := d\phi$. In a flat trivialization of $E$, the section $\phi$ is a harmonic function, so $dv=0$ and $d^*v=0$. On overlaps, the local representatives of $\phi$ differ by maps of the form $s \mapsto \pm s+c$, so their differentials agree up to sign. Therefore, $v$ is a multivalued-harmonic 1-form. Moreover, $v$ is nonzero, since $d \phi \equiv 0$ would imply $\phi$ is a parallel section of $E$.

It remains to check translation invariance. The form $v$ has a single-valued-harmonic lift near every point of $U$. At each point of $K$, continuation around a small meridian takes a local harmonic branch of $v$ to its negative. These are distinct as germs, since unique continuation and $v \not\equiv 0$ imply that $v$ cannot vanish on an open set. Hence $K$ is precisely the branching set of $v$.

If $v$ were invariant under translations $p \mapsto p+ta$ for some nonzero $a \in \mathbb{R}^3$, these translations would preserve $K$. Differentiating at $t=0$ gives $a\in T_pK$ for every $p\in K$. A round circle has two points with nonparallel tangent lines; therefore, $a=0$, which is a contradiction.
\end{proof}

\section{Holomorphic sections of monopole bundles}\label{hol-sec-mon}

The goal of this section is to give an explicit description of the space of Fueter sections of monopole bundles over $\Sigma_g \times S^1$, or equivalently of $I(-e_3)$-holomorphic sections over $\Sigma_g$. In Subsection \ref{Monopole-Moduli-spaces}, we recall the Hurtubise--Donaldson rational map description of monopole moduli spaces and give an affine description of the moduli space of centered monopoles. In Subsection \ref{sections}, we realize the monopole bundle over a Riemann surface as a fiber subbundle of a complex vector bundle. We use such embeddings in Subsections \ref{holomorphic-sections-universal} and \ref{holomorphic-sections-centered} to compute the section spaces of the covering and centered targets, respectively, which proves Theorem \ref{holomorphic-monopole}.

\subsection{Monopole moduli spaces and the spaces of rational maps}\label{Monopole-Moduli-spaces}

\begin{definition}[Monopole moduli spaces]
Let $P = \mathbb{R}^3 \times SU(2)$ be the trivial principal $SU(2)$-bundle over $\mathbb{R}^3$, and $ad(P) = \mathbb{R}^3 \times \mathfrak{su}(2)$ the associated adjoint bundle. Let $\mathcal{A}(P)$ be the space of smooth connections on $P$ and $\Gamma(ad(P))$ the space of smooth sections of $ad(P)$. For any positive integer $k$, define
\begin{align*}
\mathcal{C}_k
:= \left\{ (A,\phi) \in \mathcal{A}(P)\times \Gamma(ad(P)) \middle| 
\begin{aligned}
& F_A = *D_A\phi,\\
& \frac{1}{2}\int_{\mathbb{R}^3}\left(|F_A|^2 + |D_A\phi|^2\right) dx < \infty,\\
& \lim_{|x|\to\infty}\|\phi(x)\| = 1,\\
& \deg\!\left(\frac{\phi}{\|\phi\|} : S_R^2 \to S^2\right) = k
   \text{ for all sufficiently large }R
\end{aligned}
\right\}.
\end{align*}
Let $\mathcal{G}$ denote the gauge group. We impose the standard framed monopole boundary conditions of \cite{atiyah2014geometry} on  $(A,\phi)$ in a chosen framing at infinity. 

The unframed monopole moduli space with charge-$k$ is 
\begin{align*}
N_k := \mathcal{C}_k / \mathcal{G} .
\end{align*}
Fix a direction in $\mathbb{R}^3$, say the $x_3$-direction. Let
\begin{align*}
\sigma = \begin{pmatrix} i & 0 \\ 0 & -i \end{pmatrix}.
\end{align*} Define
\begin{align*}
\mathcal{C}_k^{\mathrm{fr}} 
:= \left\{ (A,\phi) \in \mathcal{C}_k  \middle| 
\phi(0,0,x_3) \to \sigma \ \text{as } x_3\to\infty \right\}
\quad 
\text{ and }
\quad 
\mathcal{G}^{\mathrm{fr}} := \Bigl\{ g \in \mathcal{G}  \Big|  
\lim_{x_3\to\infty} g(0,0,x_3) = 1 \Bigr\}.
\end{align*}
The framed monopole moduli space with charge-$k$ is
\begin{align*}
M_k := \mathcal{C}_k^{\mathrm{fr}} / \mathcal{G}^{\mathrm{fr}} .
\end{align*}
Let $T\cong\mathbb{R}^3$ be the translation group of $\mathbb{R}^3$, acting on
$M_k$ and $N_k$.  
The centered monopole moduli space with charge-$k$ is
\begin{align*}
M_k^\circ := (M_k/ U(1))/T = N_k/T .
\end{align*}
Its fundamental group is $\pi_1(M_k^\circ) \cong \mathbb{Z}_k$. We denote the universal cover of monopole moduli spaces, which is a k-fold cover, by $\widetilde M_k^\circ$.
\end{definition}

The key result we will use, which allows us to choose monopole moduli spaces as the target fiber for our Fueter sections, is the following.

\begin{proposition}[Atiyah--Hitchin \cite{atiyah2014geometry}]
    The spaces $M_k$ and $M_k^\circ$ are smooth hyperkähler manifolds of real dimensions $4k$ and $4k - 4$, respectively, each equipped with a rotating $SO(3)$-action. Furthermore, the hyperkähler structure and the rotating $SO(3)$-action on $M_k^\circ$ lift to $\widetilde M_k^\circ$.
\end{proposition}

Here is the algebro-geometric description:

\begin{proposition}[Donaldson–Hurtubise \cite{donaldson1984nahm,hurtubise1985monopoles}]
For every unit vector $x = (x_1, x_2, x_3) \in S^{2} \subset \mathbb{R}^{3}$, there are biholomorphic correspondences $M_k \cong R_k, M_k^\circ \cong R_k^\circ, \widetilde{M}_k^\circ \cong \widetilde{R}_k^\circ$ where each monopole moduli space is equipped with the complex structure $x_1I + x_2J + x_3K$, and $R_k, R_k^{\circ}, \widetilde{R}_k^{\circ}$ are the following spaces of degree-$k$ rational maps $f : \mathbb{P}^{1} \to \mathbb{P}^{1}$ with $f(\infty)=0$. Such a map has the normal form
\begin{align*}
f(z)=
\frac{\sum_{i=0}^{k-1}a_i z^i}
{z^k+\sum_{i=0}^{k-1}b_i z^i}.
\end{align*}
Writing $\ \Delta(f) := \Delta(a,b):=\det\operatorname{Syl}(a,b)$, where
$\operatorname{Syl}(a,b)$ is the $(2k-1)\times(2k-1)$ Sylvester matrix
\begin{align*}
\operatorname{Syl}(a,b)=
\begin{pmatrix}
a_{k-1}&a_{k-2}&\cdots&a_0&&&\\
&a_{k-1}&a_{k-2}&\cdots&a_0&&\\
&&\ddots&\ddots&&\ddots&\\
&&&a_{k-1}&a_{k-2}&\cdots&a_0\\
1&b_{k-1}&b_{k-2}&\cdots&b_0&&\\
&1&b_{k-1}&b_{k-2}&\cdots&b_0&\\
&\ddots&\ddots&&\ddots&\ddots&\\
&&1&b_{k-1}&b_{k-2}&\cdots&b_0
\end{pmatrix},
\end{align*}
the condition $\Delta(a,b) \neq 0$ is equivalent to the numerator and
denominator having no common factor. Then,
\begin{align*}
R_k
    &:= \Bigl\{  f(z) =
       \frac{\sum_{i=0}^{k-1} a_i z^i}{z^k + \sum_{i=0}^{k-1} b_i z^i}
       \ \Big|\ \Delta(a,b) \neq 0 \Bigr\},\\
R_k^{\circ}
    &:= \Bigl\{  f(z) =
       \frac{\sum_{i=0}^{k-1} a_i z^i}{z^k + \sum_{i=0}^{k-2} b_i z^i} \ \Big|\ \Delta(a,b) \neq 0 \Bigr\}
       \Big/ \sim,\quad f \sim \lambda f,\ \lambda \in \mathbb{C}^*,\\
\widetilde{R}_k^{\circ}
    &:= \Bigl\{  f(z) =
       \frac{\sum_{i=0}^{k-1} a_i z^i}{z^k + \sum_{i=0}^{k-2} b_i z^i}
       \ \Big|\ \Delta(a,b) = 1 \Bigr\},
\end{align*}
all equipped with their standard complex structure as the spaces of rational maps.
\end{proposition}

\begin{corollary}
For every point $x = (x_1,x_2,x_3) \in S^{2} \subset \mathbb{R}^{3}$, there are holomorphic embeddings
\begin{align*}
M_k \hookrightarrow \mathbb{C}^{2k}, \qquad
M_k^\circ \hookrightarrow \mathbb{CP}^{k-1} \times \mathbb{C}^{k-1}, \qquad
\widetilde{M}_k^\circ \hookrightarrow \mathbb{C}^{2k-1},
\end{align*}
obtained by composing the biholomorphisms
$M_k \cong R_k,  M_k^\circ \cong R_k^\circ,  \widetilde{M}_k^\circ \cong \widetilde{R}_k^\circ$
with the map
\begin{align*}
f(z) = \frac{\sum_{i=0}^{k-1} a_i z^i}{z^k + \sum_{i=0}^{k-1} b_i z^i}
\longmapsto (a,b), \qquad \left(([a],b) \text{ in the case of } R_k^\circ\right).
\end{align*}
\end{corollary}

Here we recall a different description of $\Delta(a,b)$, which we will use in Subsection \ref{holomorphic-sections-universal}.

\begin{lemma}[{\cite[Theorem 1.10(ii)]{janson2007resultant}}]\label{resultantrootslemma}
Let $a(z)$ and $b(z)$ be the polynomials
\begin{align*}
a(z)=\sum_{i=0}^{k-1}a_i z^i, \qquad
b(z)=z^k+\sum_{i=0}^{k-1}b_i z^i,
\end{align*}
and let $w_1,\dots,w_k$ be the roots of $b$, counted with multiplicity. Then
\begin{align*}
\Delta(a,b)=\prod_{j=1}^k a(w_j).
\end{align*}
\end{lemma}

Note that $M_k \cong R_k$ and $\widetilde{M}_k^\circ \cong \widetilde{R}_k^\circ$ are realized as affine varieties. It is also useful to give an explicit affine realization of $R_k^\circ$. To do so, we set some notation.

\begin{definition}[Set of degree-$k$ multi-indices]
The set
\begin{align*}
\mathcal{A}_k
=
\left\{
\nu = (\nu_0,\ldots,\nu_{k-1}) \in \mathbb{Z}_{\geq 0}^k \; | \;
|\nu|:=\sum_{i=0}^{k-1}\nu_i=k
\right\}
\end{align*}
is called the set of degree-$k$ multi-indices in $k$ variables. Fix the lexicographic ordering
\begin{align*}
\mathcal{A}_k=\{\nu^{(1)},\ldots,\nu^{(N)}\},
\qquad
\nu^{(1)}<_{\mathrm{lex}}\cdots<_{\mathrm{lex}}\nu^{(N)},
\qquad
N=|\mathcal{A}_k|=\binom{2k-1}{k}.
\end{align*}
For each $\nu\in \mathcal{A}_k$, let $\iota(\nu)$ be the unique index in $\{1,\ldots,N\}$ such that
\begin{align*}
\iota(\nu)=j \quad \Longleftrightarrow \quad \nu=\nu^{(j)}.
\end{align*}
Furthermore, for any $a=(a_0,\ldots,a_{k-1}) \in \mathbb{C}^k$ and $\nu\in \mathcal{A}_k$, we define
\begin{align*}
a^\nu := \prod_{i=0}^{k-1}a_i^{\nu_i}.
\end{align*}
\end{definition}

Focusing on $R_k^\circ$ and $\widetilde{R}_k^\circ$, we let $b_{k-1} = 0$ for the rest of this section. The resultant $\Delta(a,b)$ is homogeneous of degree $k$ in $a_0,\ldots,a_{k-1}$; therefore, it has a unique expansion of the form:
\begin{align*}
\Delta(a,b)
=
\sum_{j=1}^N c_j(b)a^{\nu^{(j)}}
\qquad \text{ for some } \qquad
c_j(b) \in \mathbb{C} [b_0,\ldots,b_{k-2}].
\end{align*}
For $\nu \in \mathcal{A}_k$, write $c_{\iota(\nu)}(b)$ for the coefficient of $a^\nu$ in this expansion.

To obtain an affine realization of $R_k^\circ$, we define the following affine variety:

\begin{definition}
The affine variety $V_k^\circ$ is defined by
\begin{align*}
V_k^\circ
=
\left\{
(z,b) \in \mathbb{C}^N\times\mathbb{C}^{k-1} \; | \;
z_i z_j=z_r z_s  \text{ whenever } 
\nu^{(i)}+\nu^{(j)} = \nu^{(r)}+\nu^{(s)},
\widetilde{\Delta}(z,b)=1 
\right\},
\end{align*}
where $i,j,r,s\in \{1,\ldots,N\}$ and $\widetilde{\Delta}(z,b) := \sum_{j=1}^N c_j(b)z_j$.
\end{definition}

Before stating the connection between these spaces and $R_k^\circ$, just to get a sense of these spaces, let's look at their descriptions explicitly when $k=2$ and $k=3$.

\begin{example}\label{example}
For $k=2$, we have $\mathcal{A}_2 = \{(0,2),(1,1),(2,0)\}$ and
\begin{align*}
V_2^\circ =\{(z_1,z_2,z_3,b_0) \in \mathbb{C}^4 \; | \; z_1z_3=z_2^2,\quad z_3+b_0z_1=1\}.
\end{align*}
For $k=3$, the elements of $\mathcal{A}_3$, in order, are
\begin{align*}
\begin{gathered}
(0,0,3),\ (0,1,2),\ (0,2,1),\ (0,3,0),\ (1,0,2),\\
(1,1,1),\ (1,2,0),\ (2,0,1),\ (2,1,0),\ (3,0,0).
\end{gathered}
\end{align*}
Then $V_3^\circ$ consists of the points $(z_1,\ldots,z_{10},b_0,b_1) \in \mathbb{C}^{12}$ satisfying
\begin{align*}
\begin{aligned}
z_1z_3    &= z_2^2,     & z_2z_7    &= z_4z_5,    & z_3z_9    &= z_6z_7,\\
z_1z_4    &= z_2z_3,    & z_2z_8    &= z_5z_6,    & z_3z_{10} &= z_6z_9,\\
z_1z_6    &= z_2z_5,    & z_2z_9    &= z_3z_8,    & z_3z_{10} &= z_7z_8,\\
z_1z_7    &= z_2z_6,    & z_2z_9    &= z_5z_7,    & z_4z_8    &= z_6z_7,\\
z_1z_7    &= z_3z_5,    & z_2z_9    &= z_6^2,     & z_4z_9    &= z_7^2,\\
z_1z_8    &= z_5^2,     & z_2z_{10} &= z_5z_9,    & z_4z_{10} &= z_7z_9,\\
z_1z_9    &= z_2z_8,    & z_2z_{10} &= z_6z_8,    & z_5z_7    &= z_6^2,\\
z_1z_9    &= z_5z_6,    & z_3z_6    &= z_4z_5,    & z_5z_9    &= z_6z_8,\\
z_1z_{10} &= z_5z_8,    & z_3z_7    &= z_4z_6,    & z_5z_{10} &= z_8^2,\\
z_2z_4    &= z_3^2,     & z_3z_8    &= z_5z_7,    & z_6z_9    &= z_7z_8,\\
z_2z_6    &= z_3z_5,    & z_3z_8    &= z_6^2,     & z_6z_{10} &= z_8z_9,\\
z_2z_7    &= z_3z_6,    & z_3z_9    &= z_4z_8,    & z_7z_{10} &= z_9^2,
\end{aligned}
\end{align*}
together with the resultant equation
\begin{align*}
z_{10}-2b_1z_8+b_1z_7+3b_0z_6+b_1^2z_5
-b_0z_4-b_0b_1z_2+b_0^2z_1=1.
\end{align*}
Although $V_3^\circ$ is given by $37$ equations in $\mathbb{C}^{12}$, these equations are not independent. The $36$ quadratic relations cut out the cone of degree 3 monomials in three variables, which has dimension $3$ in $\mathbb{C}^{10}$. Including the two coefficients $b_0,b_1$ and imposing the resultant equation gives $\dim V_3^\circ=3+2-1=4$.
\end{example}

Here we get the affine variety description of $R^\circ_k$:

\begin{proposition}\label{Affine-Variety-M0}
We have a biholomorphic identification $R^\circ_k \cong V^\circ_k$.
\end{proposition}

\begin{proof}
We prove the Proposition by constructing an explicit one-to-one correspondence $\Phi: R_k^\circ \longrightarrow V_k^\circ$ and showing it is a biholomorphism.

\medskip
\noindent
\textbf{Step 1: Defining $\Phi$.}
Let
\begin{align*}
\Phi:R_k^\circ \longrightarrow V_k^\circ, \qquad
[(a,b)] \longmapsto (z,b),
\qquad
z_j = \frac{a^{\nu^{(j)}}}{\Delta(a,b)}
\quad (1\leq j\leq N).
\end{align*}
Both $a^{\nu^{(j)}}$ and $\Delta(a,b)$ are homogeneous of degree $k$ in $a$. Hence $z_j$ is unchanged when $a$ is replaced by $\lambda a$, for $\lambda\in \mathbb{C}^*$, so $\Phi$ is well-defined on the quotient.

If $\nu^{(i)}+\nu^{(j)}=\nu^{(r)}+\nu^{(s)}$, then
\begin{align*}
z_i z_j
=
\frac{a^{\nu^{(i)}+\nu^{(j)}}}{\Delta(a,b)^2}
=
\frac{a^{\nu^{(r)}+\nu^{(s)}}}{\Delta(a,b)^2}
=
z_r z_s.
\end{align*}
Moreover,
\begin{align*}
\sum_{j=1}^N c_j(b)z_j
=
\frac{\sum_{j=1}^N c_j(b)a^{\nu^{(j)}}}{\Delta(a,b)}
=1.
\end{align*}
Thus $\Phi$ takes values in $V_k^\circ$. Its coordinate functions are holomorphic in projective coordinate charts, since $\Delta(a,b)\ne0$ on $R_k^\circ$. Therefore $\Phi$ is holomorphic.

\medskip
\noindent
\textbf{Step 2: An identity.}
Suppose that
\begin{align*}
\alpha^{(1)} + \cdots + \alpha^{(m)}
=
\beta^{(1)} + \cdots + \beta^{(m)},
\qquad
\alpha^{(r)}, \beta^{(r)} \in \mathcal{A}_k.
\end{align*}
Then the quadratic relations defining $V_k^\circ$ imply
\begin{align}\label{product}
\prod_{r=1}^m z_{\iota(\alpha^{(r)})}
=
\prod_{r=1}^m z_{\iota(\beta^{(r)})}.
\end{align}

To see this, arrange the $\alpha^{(r)}$'s and $\beta^{(r)}$'s as the rows of two nonnegative integer matrices. Every row sum is $k$, and the assumed equality says that the two matrices have the same column sums. Such matrices can be connected by a sequence of $2\times2$ switches: subtract $1$ from two opposite entries and add $1$ to the other two, with all entries remaining nonnegative. Each switch replaces two row indices $\gamma,\delta$ by $\gamma-e_i+e_j,\delta+e_i-e_j$. Since the sum of these indices is unchanged, the corresponding quadratic relation preserves the product of the coordinates. A sequence of switches therefore gives \ref{product}.

\medskip
\noindent
\textbf{Step 3: $\Phi$ is surjective.}
Take $(z,b) \in V_k^\circ$. Since
\begin{align*}
\sum_{j=1}^N c_j(b)z_j=1,
\end{align*}
some coordinate $z_{\iota(\nu)}$ is nonzero. Applying \ref{product} to $k$ copies of $\nu$, and to the collection consisting of $\nu_i$ copies of $ke_i$ for each $0\leq i<k$, we get
\begin{align*}
z_{\iota(\nu)}^k
=
\prod_{i=0}^{k-1}z_{\iota(ke_i)}^{\nu_i}.
\end{align*}
Consequently, since $|\nu|=k>0$, there is some $\ell$ with $\nu_\ell>0$ and $z_{\iota(ke_\ell)}\ne0$. Let
\begin{align*}
t:=z_{\iota(ke_\ell)},
\qquad
w_i:=z_{\iota((k-1)e_\ell+e_i)}
\quad \text{ where } \quad 0 \leq i<k.
\end{align*}
In particular, $w_\ell=z_{\iota((k-1)e_\ell+e_\ell)} =z_{\iota(ke_\ell)} =t$.

Let $\nu \in \mathcal{A}_k$. For $\nu_i > 0$ and $i \ne \ell$, the quadratic relation corresponding to 
\begin{align*} 
\nu+ke_\ell = \left( (k-1)e_\ell+e_i\right) + \left(\nu-e_i+e_\ell \right),
\end{align*} 
implies
\begin{align*} 
z_{\iota(\nu)} t = w_i z_{\iota(\nu-e_i+e_\ell)}. 
\end{align*} 
Applying these relations repeatedly, moving each unit of $\nu$ into its $\ell$-th coordinate, we get 
\begin{align}\label{Eq}
    z_{\iota(\nu)} t^{k-1} = \prod_{i=0}^{k-1}w_i^{\nu_i}. 
\end{align}
Since $t\ne0$, Equation (\ref{Eq}) implies 
\begin{align*} 
\Delta(w,b) = \sum_{j=1}^N c_j(b)w^{\nu^{(j)}} = t^{k-1}\sum_{j=1}^N c_j(b)z_j = t^{k-1} \ne 0.
\end{align*} 
Thus $(w,b)$ represents a point of $R_k^\circ$. Equation (\ref{Eq}) also shows that 
\begin{align*} 
\frac{w^{\nu^{(j)}}}{\Delta(w,b)} = z_j \qquad \text{ where } 1 \leq j \leq N. 
\end{align*} 
Therefore $\Phi([w,b])=(z,b)$, which proves the surjectivity.

\medskip
\noindent
\textbf{Step 4: $\Phi$ is injective.}
Suppose $\Phi([a,b])=\Phi([a',b'])$. Then $b=b'$, and the corresponding $z$-coordinates agree. Choose $\ell$ such that $z_{\iota(ke_\ell)} \ne 0$. By the definition of $\Phi$,
\begin{align*} 
\frac{z_{\iota((k-1)e_\ell+e_i)}}{z_{\iota(ke_\ell)}} = \frac{a_i}{a_\ell} \qquad \text{ and } \qquad \frac{z_{\iota((k-1)e_\ell+e_i)}}{z_{\iota(ke_\ell)}} = \frac{a'_i}{a'_\ell},
\end{align*} 
for every $i$. Since the $z$-coordinates in these ratios are the same for both points, it follows that 
\begin{align*} 
\frac{a_i}{a_\ell}=\frac{a'_i}{a'_\ell} 
\qquad
\text{ for every } \qquad i. 
\end{align*} 
Therefore, $a$ and $a'$ are proportional; hence, $[a]=[a']$. Together with $b=b'$, this implies $[a,b]=[a',b']$ in $R_k^\circ$. Therefore $\Phi$ is injective.

\medskip
\noindent
\textbf{Step 5: The inverse of $\Phi$ is holomorphic.} For $0 \leq \ell < k$, let 
\begin{align*} 
U_\ell = \{(z,b) \in V_k^\circ \; | \; z_{\iota(ke_\ell)} \ne 0 \}.
\end{align*} 
These open sets cover $V_k^\circ$, by the argument in Step 3. On $U_\ell$, the inverse is given by \begin{align*} (z,b)\longmapsto \left( \left[ z_{\iota((k-1)e_\ell+e_0)}: \cdots: z_{\iota((k-1)e_\ell+e_{k-1})} \right], b \right). \end{align*}
The $\ell$-th projective coordinate is $z_{\iota(ke_\ell)} \ne 0$, so this formula is holomorphic on $U_\ell$. The local formulas agree on overlaps because $\Phi$ is injective. Therefore, $\Phi^{-1}$ is holomorphic, and $\Phi$ is a biholomorphism.
\end{proof}

\subsection{Weights and the monopole bundles}\label{sections}

We realized the space of centered monopoles with charge-$k$ as an affine variety in $\mathbb{C}^{N+k-1}$. This provides the starting point for realizing the monopole bundle over a Riemann surface as a fiber subbundle of a complex vector bundle
\begin{align*} 
 P_{U(1)} \times_{U(1)} R_k^\circ  \subset  P_{U(1)} \times_{U(1)} \mathbb{C}^{N+k-1}.
\end{align*}
But to do so, we first need to extend the $U(1)$-action from $R_k^\circ$ to a $U(1)$ action on $\mathbb{C}^{N+k-1}$, which would define the ambient complex vector bundle $P_{U(1)} \times_{U(1)} \mathbb{C}^{N+k-1}$.

The action of the subgroup $U(1)\subset SO(3)$ in the Donaldson--Hurtubise presentation can be described explicitly (see Page 18 of \cite{atiyah2014geometry}). It is given by

\begin{proposition} 
Consider the $SO(3)$-action on the monopole moduli spaces, and let $U(1)\subset SO(3)$ be the subgroup corresponding to the chosen $x_3$-axis. Under the identification $M_k^\circ\cong R_k^\circ$, the induced action is
\begin{align*} 
\lambda \cdot [f(z)] = [f(\lambda^{-1}z)], \qquad \lambda \in  U(1).
\end{align*} 
This action lifts to the universal cover $\widetilde M_k^\circ \cong \widetilde R_k^\circ$, where the lifted action is given by
\begin{align*} 
\lambda \cdot f(z) = \lambda^{-k} f(\lambda^{-1}z), \qquad \lambda\in U(1). 
\end{align*} 
\end{proposition}

The proposition above helps us to extend the $U(1)$-action to the ambient affine space.

\begin{proposition}\label{Weights-Coefficients}
The $U(1)$-action on $\widetilde{R}_k^\circ$ extends to an action by holomorphic transformations of $\mathbb{C}^{2k-1}$. In the coordinates
\begin{align*}
(a_0, \ldots ,a_{k-1},b_0, \ldots ,b_{k-2}),
\end{align*}
the weights are
\begin{align*}
(0,-1,-2, \ldots ,-(k-1), k,k-1, \ldots ,2).
\end{align*}
In particular, this action preserves $\widetilde{R}_k^\circ$.

Under the identification $R_k^\circ\cong V_k^\circ$, the induced $U(1)$-action on $V_k^\circ$ extends to an action by holomorphic transformations of $\mathbb{C}^{N+k-1}$. We write $\nu^{(j)}=(\nu_0^{(j)},\ldots,\nu_{k-1}^{(j)})$ for the exponent vector appearing in $z_j$. In the coordinates $(z_1, \ldots ,z_N,b_0, \ldots ,b_{k-2})$, this action is given by
\begin{align*}
\lambda \cdot (z_1, \ldots ,z_N,b_0, \ldots ,b_{k-2})
=
\left(
\lambda^{-\sum_{i=0}^{k-1}i\nu_i^{(1)}}z_1, \ldots ,
\lambda^{-\sum_{i=0}^{k-1}i\nu_i^{(N)}}z_N, 
\lambda^k b_0,\lambda^{k-1}b_1, \ldots ,\lambda^2b_{k-2}
\right).
\end{align*}
\end{proposition}

\begin{proof}
Let
\begin{align*}
f(z)=
\frac{\sum_{i=0}^{k-1}a_i z^i}
     {z^k + \sum_{i=0}^{k-2}b_i z^i}
\in \widetilde{R}_k^\circ.
\end{align*}
The $U(1)$-action is given by
\begin{align*}
\lambda \cdot f(z)=\lambda^{-k} f(\lambda^{-1}z).
\end{align*}
Consequently,
\begin{align*}
\lambda\cdot f(z)
=
\frac{\sum_{i=0}^{k-1}\lambda^{-i}a_i z^i}
     {z^k+\sum_{i=0}^{k-2}\lambda^{k-i}b_i z^i}.
\end{align*}
Therefore, the induced action on the coefficients is given via
\begin{align*}
a_i \longmapsto \lambda^{-i}a_i
\quad \text{ for } \quad  0\leq i\leq k-1,
\qquad \text{ and } \qquad
b_i \longmapsto \lambda^{k-i}b_i
\quad \text{ for } \quad 0\leq i\leq k-2.
\end{align*}
These formulas define a linear action of $U(1)$ on $\mathbb{C}^{2k-1}$. The determinant $\Delta$ is invariant under the action of $U(1)$. To see this, note that the roots of $\lambda\cdot b$ are $\lambda w_j$ and $(\lambda\cdot a)(\lambda w_j)=a(w_j)$. Lemma \ref{resultantrootslemma} then gives $\Delta(\lambda\cdot a,\lambda\cdot b)=\Delta(a,b)$. Therefore, this action preserves the condition $\Delta(a,b)=1$, and hence preserves $\widetilde{R}_k^\circ$. Since $[\lambda^{-k}f(\lambda^{-1}z)] = [f(\lambda^{-1}z)]$ in $R_k^\circ$, this action lifts the given action on $R_k^\circ$.

By definition,
\begin{align*}
z_j=\frac{a^{\nu^{(j)}}}{\Delta(a,b)},
\qquad
a^{\nu^{(j)}}=\prod_{i=0}^{k-1}a_i^{\nu_i^{(j)}}.
\end{align*}
Under the $U(1)$-action, $a_i\mapsto\lambda^{-i}a_i$, so
\begin{align*}
a^{\nu^{(j)}}\longmapsto
\prod_{i=0}^{k-1}(\lambda^{-i}a_i)^{\nu_i^{(j)}}
=
\lambda^{-\sum_{i=0}^{k-1}i\nu_i^{(j)}}a^{\nu^{(j)}}.
\end{align*}
Since $\Delta$ is invariant under this action,
$\Delta(\lambda\cdot a,\lambda\cdot b)=\Delta(a,b)$. Therefore,
\begin{align*}
\lambda\cdot z_j
=
\frac{\lambda^{-\sum_{i=0}^{k-1}i\nu_i^{(j)}}a^{\nu^{(j)}}}
     {\Delta(a,b)}
=
\lambda^{-\sum_{i=0}^{k-1}i\nu_i^{(j)}}z_j.
\end{align*}
Together with the weights of the $b_i$, this gives the displayed
$U(1)$-action on the ambient space $\mathbb{C}^{N+k-1}$. 
\end{proof}

\subsection{Holomorphic sections of the fiberwise universal cover}\label{holomorphic-sections-universal}

In the case of monopole bundles, this choice of complex structure determined biholomorphic identifications $\widetilde{M}_k^\circ \cong \widetilde{R}_k^\circ \subset \mathbb{C}^{2k-1}$ and $M^\circ_k \cong V^\circ_k \subset \mathbb{C}^{N} \times \mathbb{C}^{k-1}$. Under the actions of $U(1)$ on the affine varieties $\widetilde{R}^\circ_k, V^\circ_k$ from Proposition \ref{Weights-Coefficients}, we get the following bundles on $\Sigma_g$ as the associated bundles
\begin{align*}
    \mathfrak{X}^\circ_k|_{\Sigma_g} = P_{U(1)} \times_{U(1)} V^\circ_k \to \Sigma_g,\\
    \mathfrak{Y}^\circ_k|_{\Sigma_g} = P_{U(1)} \times_{U(1)} \widetilde{R}^\circ_k \to \Sigma_g.
\end{align*}
Let $\mathcal{M}(\Sigma_g,\mathfrak{Y}^\circ_k|_{\Sigma_g})$ denote the space of $I(-e_3)$-holomorphic sections of $\mathfrak{Y}^\circ_k|_{\Sigma_g}$. The main theorem of this subsection is the following:

\begin{theorem}\label{anti-hol-cover}
The space $\mathcal{M}(\Sigma_g,\mathfrak{Y}^\circ_k|_{\Sigma_g})$ is biholomorphic to
\begin{itemize}
\item when $g = 0$, the space $\mathbb{Z}_k \times \mathbb{C}^{(k-1)(k+1)}$;

\item when $g = 1$, the space $\widetilde{M}_k^\circ$;

\item when $g \geq 2$, the space $\mathbb{Z}_k \times \mathbb{C}^{(g-1)(k^2-1)}$.
\end{itemize}
\end{theorem}
 
The rest of this subsection is devoted to proving this theorem.

\begin{proof}
Let $L = T^*\Sigma_g$. By Proposition \ref{Weights-Coefficients}, the $U(1)$ action on $\widetilde{R}^\circ_k \subset \mathbb{C}^{2k-1}$ is given by the weights
\begin{align*}
(0,-1,-2,...,-(k-1),k,k-1\dots,2).
\end{align*}
Therefore, we should find anti-holomorphic sections of the vector bundle 
\begin{align*} 
E = (\oplus^{k-1}_{i=0} L^i) \oplus (\oplus^{k-2}_{i=0} L^{-(k-i)}). 
\end{align*}
Anti-holomorphic sections of $E$ are identified with the holomorphic sections of the conjugate bundle $\overline{E}$, and therefore, with tuples $(a_i,b_j)$ of sections
$a_i \in H^0(L^{-i})$ where $0 \leq i \leq k-1$ and $b_j \in H^0(L^{k-j})$ where $0 \leq j \leq k-2$, where we would restrict to the ones satisfying the condition $\Delta(a,b) =1$. 

We break into three cases depending on the genus:

\medskip

\noindent 
\textbf{(1) Genus $0$:} All components $b_j$ must vanish, since $L$ and therefore $L^{k-j}$ have negative degrees. Via Lemma \ref{resultantrootslemma}, the resultant of the numerator and denominator of
\begin{align*}
\frac{\sum_{i=0}^{k-1}a_i z^i}{z^k}
\end{align*}
is given by $a(0)^k=a_0^k$, since all $k$ roots of $z^k$ are zero. Then our condition $\Delta(a,b)=1$ becomes $a_0^k=1$. There are then $k$ choices for $a_0$ and the other sections can be chosen arbitrarily. This shows that the moduli space is
\begin{align*}
\mathbb{Z}_k \times (\oplus_{i=1 }^{k-1}H^0(L^{-i})).
\end{align*}
In genus $0$, we have $L^{-i} \cong \mathcal{O}_{\mathbb{P}^1}(2i)$, and therefore, $h^0(L^{-i}) = 2i+1$. Therefore, the dimension of this space is 
\begin{align*}
\sum_{i=0}^{k-1}(2i+1) = (k-1)(k+1),
\end{align*}
and the space is biholomorphic to 
\begin{align*}
\mathcal{M}(\Sigma_g,\mathfrak{Y}^\circ_k|_{\Sigma_g}) \cong \mathbb{Z}_k \times \mathbb{C}^{(k-1)(k+1)}.
\end{align*}

\medskip

\noindent 
\textbf{(2) Genus $1$:} In this case, since $L$ is trivial, all components must be constants, and therefore, we get the following identification
\begin{align*}
\mathcal{M}(\Sigma_g,\mathfrak{Y}^\circ_k|_{\Sigma_g}) = \widetilde{R}^\circ_k.
\end{align*}

\medskip

\noindent 
\textbf{(3) Genus $\ge 2$:} In this case the canonical bundle $L$ has positive degree $2g-2$; therefore, the $a_i$ vanish for $i > 0$. The section $a_0$ is constant and the coefficients $b_j$ are arbitrary. Again using Lemma \ref{resultantrootslemma}, the resultant of
\begin{align*}
\frac{a_0}{z^k + \sum_{i=0}^{k-2} b_i z^i}
\end{align*}
is equal to $a_0^k$. Our constraint becomes $a_0^k = 1$; therefore, there are $k$ choices for $a_0$. This shows the moduli space is 
\begin{align*}
\mathbb{Z}_k \times (\oplus^{k-2}_{i=0} H^0(L^{(k-i)})).
\end{align*}
By Riemann--Roch the space $H^0(\Sigma_g, L^i)$ has dimension $g$ for $i=1$ and $(2i-1)(g-1)$ for $i>1$. The space of these sections has the dimension
\begin{align*} 
\sum_{i=2}^{k} (2i-1)(g-1) = (g-1)[k(k+1)-2-(k-1)]= (g-1)(k^2-1),
\end{align*}
and is biholomorphic to
\begin{align*}
\mathbb{Z}_k \times \mathbb{C}^{(g-1)(k^2-1)}.
\end{align*}
\end{proof}

\subsection{Holomorphic sections of the centered monopole bundles}\label{holomorphic-sections-centered}

To characterize the moduli space $\mathcal{M}(\Sigma_g, \mathfrak{X}^\circ_k|_{\Sigma_g})$, we use the biholomorphic identification of $R^\circ_k$ with the affine variety $V^\circ_k \subset \mathbb{C}^N \times \mathbb{C}^{k-1}$ constructed in Proposition \ref{Affine-Variety-M0}.

\begin{theorem}
The moduli space $\mathcal{M}(\Sigma_g,\mathfrak{X}^\circ_k|_{\Sigma_g})$ is biholomorphic to
\begin{itemize}

\item when $g=0$, the space $\mathbb{C}^{(k-1)(k+1)}$;

\item when $g=1$, the space $R^\circ_k$;

\item when $g \geq 2$, the space $\mathbb{C}^{(g-1)(k^2-1)}$.
\end{itemize}
\end{theorem}

\begin{proof}
By the description of the weights in Proposition \ref{Weights-Coefficients}, an element of $\mathcal{M}(\Sigma_g,\mathfrak{X}^\circ_k|_{\Sigma_g})$ is an anti-holomorphic section of the bundle
\begin{align*}
(\oplus_{\nu}L^{-f(\nu)}) \oplus (\oplus^{k-2}_{i=0} L^{-(k-i)}),
\end{align*}
where $\nu \in \mathcal{A}_k$ and $f(\nu) = \sum_j (-j)\nu_j$, such that the sections satisfy $\widetilde{\Delta}(z,b)=1$.

After conjugation, we have
\begin{align*}
z_i \in H^0(L^{f(\nu^{(i)})}) \qquad \text{ and } \qquad b_i \in H^0(L^{k-i}),
\end{align*}
again with the condition $\tilde{\Delta}(z,b)= 1$ and $z_i z_j=z_r z_s $, when $\nu^{(i)}+\nu^{(j)}=\nu^{(r)}+\nu^{(s)}$, everywhere on $\Sigma_g$.

We again separate into three cases according to genus:

\medskip

\noindent 
\textbf{(1) Genus $0$:} Similar to the genus 0 case in the proof of \ref{anti-hol-cover}, the components $b_i$ must vanish. Then, the resultant becomes $z_{\iota(\nu^\circ)}$, where $\nu^\circ:= (k,0,\dots,0)$. Then $z_{\iota(\nu^\circ)}$ is a uniquely determined constant and the other $z_i$ are only subject to the conditions $z_i z_j=z_r z_s$ for $\nu^{(i)}+\nu^{(j)}=\nu^{(r)}+\nu^{(s)}$. By considering the relation
\begin{align*}
\nu+(k-1)e_0+e_i=(\nu-e_0+e_i)+ke_0,
\end{align*}
where $\nu_0>0$ and $1\leq i\leq k-1$, we observe that the moduli space is determined by $z_{\iota(\nu^\circ)}$ and $z_{\iota(\kappa_i)}$ for $\kappa_i$ of the form
\begin{align*}
\kappa_i=(k-1,0,\dots,0,1,0,\dots,0),
\end{align*}
with $1$ in the $i$-th coordinate. Indeed, since $z_{\iota(\nu^\circ)}=1$, applying the relation repeatedly gives $z_{\iota(\nu)}=\prod_{i=1}^{k-1}z_{\iota(\kappa_i)}^{\nu_i}$. These products satisfy the quadratic relations for any choice of the $z_{\iota(\kappa_i)}$. Note that $f(\kappa_i)=-i$ and $L^{f(\nu)} = \mathcal{O}_{\mathbb{P}^1}(-2f(\nu))$ in genus $0$. Therefore, the moduli space is
\begin{align*}
\bigoplus_{i=1}^{k-1}H^0(\mathcal{O}_{\mathbb{P}^1}(2i)),
\end{align*}
where $H^0(\mathcal{O}_{\mathbb{P}^1}(2i)) \cong \mathbb{C}^{2i+1}$. The dimension is
\begin{align*}
\sum_{i=1}^{k-1}(2i+1)=(k-1)(k+1).
\end{align*}

\medskip

\noindent 
\textbf{(2) Genus $1$:} 
All components are constant; therefore, the moduli space is
\begin{align*}
\mathcal{M}(\Sigma_g,\mathfrak{X}^\circ_k|_{\Sigma_g}) = M^\circ_k.
\end{align*}

\medskip

\noindent 
\textbf{(3) Genus $\ge 2$:} The canonical bundle $L$ has positive degree $2g-2$; therefore, the components $z_i$ must vanish for all $i$ where $i \neq \iota(\nu^\circ)$. The resultant is given by $z_{\iota(\nu^\circ)}$, and therefore, $z_{\iota(\nu^\circ)} = 1$; furthermore, the coefficients $b_i$ are arbitrary. Therefore, the moduli space is 
\begin{align*}
\bigoplus_{i=0}^{k-2} H^0(L^{k-i}).
\end{align*}

Again applying Riemann--Roch we get $h^0(\Sigma_g, L^i) = g$ for $i=1$ and $(2i-1)(g-1)$ for $i>1$. The dimension is given by
\begin{align*} 
\sum_{i=2}^k (2i-1)(g-1) = (g-1)(k^2 -1).
\end{align*}
\end{proof}

\section{Noncompactness for higher charges on product 3-manifolds}\label{divergence}

In this section, we consider sequences of Fueter sections of charge-$k$ monopole bundles diverging to infinity on $M = \Sigma_g \times S^1$. We describe the limits of the rescaled denominator roots in the rational map description and prove Theorem \ref{theorem-divergence}.

Let $k \ge 2$ and $g \ge 2$, and fix a Hermitian metric on the canonical line bundle $L$ of $\Sigma_g$. By Theorem \ref{holomorphic-monopole} and its proof, a Fueter section $f \in \mathcal{F}(M, \mathfrak{X}_k^\circ)$ is determined by the conjugates of the coefficients in its denominator:
\begin{align*}
    b_j \in H^0(\Sigma_g, L^{k-j}), \qquad 0 \le j \le k-2.
\end{align*}

We denote the polynomial resulted from conjugating the coefficients of the denominator $b$ in the rational map description of $f$ by by $b_f$. Then, we have
\begin{align*}
    b_f(z) = z^k + \sum_{j=0}^{k-2} b_jz^j.
\end{align*}
At each $p \in \Sigma_g$, its roots belong to $L_p$. Let $w_f(p)$ be the unordered $k$-tuple of these roots, counted with multiplicity. The sum of these roots is zero since the coefficient of $z^{k-1}$ in this description is zero. Let $D_f$ be the zero set of the discriminant of $b_f$.

The real part of each root in $L_p$ is a real-valued 1-form at the point $p$. Let $v_f$ be the real $k$-valued 1-form on $M$ resulted from pulling back $\mathrm{Re}(w_f)$. Let 
\begin{align*}
    r(f) = \max_{p \in \Sigma_g} \max_{w \in w_f(p)} |w|.
\end{align*}
For any $t > 0$, we define $t \cdot f$ to be the Fueter section where the coefficient of $z^j$ is $t^{k-j}b_j$. Then,
\begin{align*}
    b_{t \cdot f} (tz) = t^k b_f(z), \qquad 
    w_{t \cdot f} = tw_f, \qquad
    D_{t \cdot f} = D_f.
\end{align*}

We use the following lemma in the proof of Theorem \ref{theorem-divergence}.

\begin{lemma}\label{spectral-lemma}
    For any Fueter section $f \in \mathcal{F}(\Sigma_g \times S^1,\mathfrak{X}_k^\circ)$, the $k$-valued real 1-form $v_f$ is continuous on $\Sigma_g \times S^1$. Away from $B_f \times S^1$ for some finite set $B_f \subset D_f$, $v_f$ is locally given by $k$ harmonic 1-forms. 
\end{lemma}

\begin{proof}
The unordered roots of a monic polynomial, considered with multiplicity, depend continuously on its coefficients. Applying this in a local holomorphic frame of $L$ above a neighborhood of a point $p \in \Sigma_g$ shows that $w_f$ is continuous on $\Sigma_g$. Taking real parts and pulling back via the projection $\pi:\Sigma_g \times S^1 \to \Sigma_g$, we get that $v_f$ is continuous everywhere on $M$.

First we consider the case where the discriminant of $b_f$ is not identically zero on $\Sigma_g$. In this case, its zero set $D_f$ is finite, since $\Sigma_g$ is compact. At each point $p \in \Sigma_g \setminus D_f$, the polynomial $b_f$ has $k$ distinct roots. Therefore, using the holomorphic implicit function theorem, each root extends to a holomorphic section of $L$ on a neighborhood of $p$. Since $L$ is the canonical line bundle, these sections are holomorphic 1-forms. Furthermore, their real parts are closed and coclosed on this neighborhood. Therefore, their pullbacks are closed and coclosed on the mentioned neighborhood times the circle in $M$. These pullbacks are the $k$ local values of $v_f$. This proves the lemma in this case with $B_f = D_f$.

Now we consider the second case, the case where the discriminant of $b_f$ is identically zero everywhere on $\Sigma_g$, and therefore, $D_f = \Sigma_g$. We choose a nonzero holomorphic 1-form $\eta$ on $\Sigma_g$. Note that such a 1-form exists since $g \ge 2$. Let $U = \{ p \in \Sigma_g \; | \; \eta(p) \ne 0\}$. We define $y : L|_U \to \mathbb{C}$ as follows. For any $p \in U$ and $z \in L_p$, let $y(p,z)$ be the unique complex number satisfying
\begin{align*}
    y(p,z) = z/\eta(p).
\end{align*}
Furthermore, on $U$ we define $c_j := b_j / \eta^{k-j}$. Each $c_j$ defines a meromorphic function on $\Sigma_g$, since in a local holomorphic frame it is a quotient of holomorphic functions. 

Let $P$ be a polynomial with meromorphic coefficients on $\Sigma_g$ defined by
\begin{align*}
    P(T) := T^k + \sum_{j=0}^{k-2} c_jT^j.
\end{align*}
For any $p \in U$, let $P_p$ denote this polynomial with its coefficients evaluated at $p$. Then for every $z \in L_p$, we have
\begin{align*}
    b_f(z) = \eta(p)^k P_p(y(p,z)).
\end{align*}
Therefore, each root $T$ of $P_p$ gives the root $T\eta(p)$ of $b_f$, with the same multiplicity.

We can write $P = P_1^{m_1} \cdots P_s^{m_s}$, where each $P_i$ is a monic polynomial that is irreducible over the field of meromorphic functions on $\Sigma_g$, the $P_i$ are pairwise distinct, with each $m_i$ a positive integer. Now we define a new polynomial, given as $Q = P_1 \cdots P_s$. Now the discriminant of $Q$ is not identically zero, as it doesn't have repeated roots. 

Let $B_f$ be the subset of $\Sigma_g$ defined as the union of the zeros of the 1-form $\eta$, the poles of the coefficients of the $P_i$, and the zeros and poles of the discriminant of $Q$. This is a finite subset of $D_f = \Sigma_g$. Now fix $p \in \Sigma_g \setminus B_f$. Each root of $Q_p$ is a simple root of exactly one of the polynomial factors $P_i$ at the point $p$. By the holomorphic implicit function theorem, this root extends to a holomorphic function $r$ on a small disk around $p$ satisfying $P_i(r) = 0$. The corresponding root of $b_f$ is the holomorphic 1-form $r\eta$, which occurs exactly $m_i$ times. This accounts for all $k$ roots, since $\sum_i m_i \deg P_i = k$. As in the first case, pulling back their real parts gives the $k$ local harmonic 1-forms defining $v_f$, counted with multiplicity.
\end{proof}

Now we prove Theorem \ref{theorem-divergence}. Before diving into the proof, the brief idea of the proof is that given a Fueter section $f$ on $\Sigma_g \times S^1$, we restrict it to $\Sigma_g$ to get the (anti-)holomorphic section, and then we consider the denominator polynomial in its rational map description. The conjugates of its coefficients are holomorphic sections on $\Sigma_g$. Let $(f_n)$ be a sequence of Fueter sections of the monopole bundle and let $t_n = r(f_n)$. For a sequence of Fueter sections escaping to infinity, we first pass to a subsequence with $t_n \to \infty$ and then divide the roots by $t_n$ so that their maximum norm is one. The resulting coefficients are bounded in a finite-dimensional space, so, after passing to a subsequence, they converge, and the unordered roots converge uniformly to the roots of the limiting polynomial. More rigorously:

\begin{proof}[Proof of Theorem \ref{theorem-divergence}]
We prove the theorem in four steps:
\begin{enumerate}
    \item We show that, after passing to a subsequence, we have $t_n \to \infty$.

    \item We prove that, after passing to a further subsequence, the rescaled roots $w_n/t_n$ converge uniformly on $\Sigma_g$ to a $k$-valued 1-form $w_\infty$ with maximum norm one.

    \item We find a finite set $S \subset \Sigma_g$ such that near any point $p \in \Sigma_g \setminus S$, the number of distinct roots is locally constant for all sufficiently large $n$ in the chosen subsequence.

    \item We prove local smooth convergence of the root branches away from $S$. Taking real parts and pulling them back to $M$ gives the claimed harmonic branches away from $S \times S^1$.
\end{enumerate}

\medskip
\noindent\textbf{Step 1. Choosing a subsequence with $t_n\to\infty$.}
Associated to the sequence of Fueter sections $(f_n)$, we have rational maps, and therefore, the polynomials $b_{f_n}$ obtained by conjugating the denominator coefficients, given as
\begin{align*}
    b_{f_n}(z) = z^k + \sum_{j=0}^{k-2} b_{j,n} z^j, \qquad \text{ where } \qquad b_{j,n} \in H^0(\Sigma_g,L^{k-j}).
\end{align*}
Fix a point $p\in\Sigma_g$ and let $\xi_1, \ldots, \xi_k$ be the roots of $b_{f_n}$ in $L_p$, counted with multiplicity. Consider the product 
\begin{align*}
    \prod_{i=1}^k (z-\xi_i).
\end{align*}
The coefficient of $z^j$ in this product is given by
\begin{align*}
    b_{j,n}(p) = (-1)^{k-j}
    \sum_{1 \le i_1< \cdots <i_{k-j} \le k}
    \xi_{i_1} \cdots \xi_{i_{k-j}}.
\end{align*}
Each factor $\xi_{i_r}$ above has norm at most $t_n$. Counting the terms and taking the supremum over $p$ shows us
\begin{align*}
    \|b_{j,n}\|_{C^0} \le \binom{k}{k-j} t_n^{k-j}.
\end{align*}
Now suppose that $(t_n)$ were bounded. Then the coefficient tuples would lie in a closed ball $K$ in the finite-dimensional vector space 
\begin{align*}
    E = \bigoplus_{j=0}^{k-2} H^0(\Sigma_g,L^{k-j}),
\end{align*}  
with norm $\|b\|=\max_{0 \leq j\leq k-2}\|b_j\|_{C^0}$. Note that $K$ is compact.

Now we show that this assumption implies a bound on the images of the Fueter sections of the sequence. Recall the genus $g\ge 2$ case of Theorem \ref{holomorphic-monopole}. Each coefficient tuple $b \in E$ determines a Fueter section, which we denote by $f_b$. In particular, we have $f_n = f_{b^{(n)}}$, where $b^{(n)}=(b_{0,n},\ldots,b_{k-2,n})$. In particular, the map
\begin{align*}
K \times M \to \mathfrak{X}_k^\circ, 
\qquad 
(b,(p,t)) \mapsto f_b(p,t)
\end{align*}
is continuous, since evaluation of the $b_j$, conjugation, and the rational map identification are continuous. The image of $K\times M$ under this map is a compact subset of $\mathfrak{X}_k^\circ$ which contains $f_n(M)$ for every $n$. This contradicts the assumption that $(f_n)$ diverges to infinity. Therefore, $(t_n)$ is unbounded, and after passing to a subsequence, we have $t_n \to \infty$.

\medskip
\noindent\textbf{Step 2. Uniform convergence of the unordered roots.}
Let $P_n$ be the monic polynomial whose roots are obtained by dividing the roots of $b_{f_n}$ by $t_n$. More explicitly:
\begin{align*}
    P_n(z) = t_n^{-k}b_{f_n}(t_nz)
    = z^k + \sum_{j=0}^{k-2} c_{j,n}z^j, \qquad \text{ where } 
    \qquad c_{j,n} = t_n^{-(k-j)} b_{j,n}.
\end{align*}
These roots form the $k$-tuple $w_n/t_n$, whose maximum norm over $\Sigma_g$ is one.

Step 1 gave us $\|c_{j,n}\|_{C^0}\le\binom{k}{k-j}$, so they are inside a closed, and therefore, compact ball in $E$. Therefore, a subsequence of $(c_{j,n})_j$ converges to a tuple $(c_{j,\infty})_j$ in $E$. These coefficients define a polynomial. Let $P_\infty$ be the monic polynomial with these coefficients and let $w_\infty(p)$ be its unordered tuple of roots in $L_p$.

Note that the distance between two unordered tuples in the same fiber is given by
\begin{align*}
    \min_{\sigma \in S_k}\max_{1 \le i \le k} |\xi_i-\zeta_{\sigma(i)}|,
\end{align*}
where $S_k$ is the group of permutations of $\{1, \ldots ,k\}$.

On any sufficiently small disk $U \subset \Sigma_g$, we can choose a smooth section $e$ of $L$ with $|e(p)|=1$ for every $p \in U$. For each $p \in U$ and each root $w$ of $P_n$ in $L_p$, let $z \in \mathbb{C}$ be the unique element such that $w = z e(p)$. Since the roots have been divided by $t_n$, we have $|z|=|w|\le 1$. 

The space of unordered $k$-tuples in the closed unit disk is compact. Let $\Phi$ be the map that sends each tuple to the coefficients of its monic polynomial. The product formula shows that the map $\Phi$ is continuous. It is injective because a monic polynomial determines its unordered tuple of roots, counted with multiplicity. Therefore, $\Phi$ is a homeomorphism onto its compact image, where $\Phi^{-1}$ is uniformly continuous. Since the image of $\Phi$ is closed, it contains the limit of the coefficient tuples in any unit frame. The same uniformly continuous map $\Phi^{-1}$ recovers the roots from the coefficients. Therefore, the uniform convergence of the coefficients implies the uniform convergence of $w_n/t_n$ to $w_\infty$ on $\Sigma_g$. Since each $w_n/t_n$ has maximum norm one, the same holds for $w_\infty$.

\medskip
\noindent\textbf{Step 3. Finding the finite exceptional set $S$.}
At this step we are looking for a finite set $S \subset \Sigma_g$ such that, on any disk whose closure is disjoint from $S$, the number of distinct roots of $P_n$ is locally constant for all sufficiently large $n$.

Fix $n$. At each $p \in \Sigma_g$, let $\lambda_{n,1}, \ldots, \lambda_{n,k}$ be the roots of $P_n(p)$, counted with multiplicity. Let $m_n(p)$ be the number of pairs $(i,j)$ where $1 \le i < j \le k$ and $\lambda_{n,i} \ne \lambda_{n,j}$. The largest count that occurs on $\Sigma_g$ is given by $\max_{p\in\Sigma_g}m_n(p)$. As $n$ varies, this maximum takes values in $\{0, \ldots , \binom{k}{2}\}$. Therefore, we can choose a subsequence and an integer $m$ such that
\begin{align*}
    \max_{p\in\Sigma_g} m_n(p) = m,
\end{align*}
for every $n$ in the subsequence.

To detect the points $p \in \Sigma_g$ where we have the equality $m_n(p)=m$, let
$A = \{(i,j) \; | \; 1 \le i < j \le k\}$. We define
\begin{align*}
    \delta_n(p) = \sum_{\substack{J\subset A \\ |J| = m}}
    \prod_{(i,j) \in J}(\lambda_{n,i}  - \lambda_{n,j})^2.
\end{align*}
For $m=0$, we let $\delta_n=1$. 

This expression is symmetric in the roots, and therefore, in a local holomorphic frame it is a polynomial in the coefficients of $P_n$. Each term takes values in $L_p^{2m}$. This shows $\delta_n$ is a holomorphic section of $L^{2m}$. If $m_n(p) < m$, every product contains a zero factor. If $m_n(p) = m$, exactly one product is nonzero, namely the product over the $m$ unequal pairs. By continuity, on a sufficiently small neighborhood near such a point these pairs still remain unequal. Furthermore, note that a repeated root cannot split in the nearby points, since that would give an additional unequal pair, which would imply the maximum should be larger than $m$. Therefore, the number of distinct roots is locally constant wherever $\delta_n$ is nonzero. 

For each $n$, the count is equal to $m$ at some point over $\Sigma_g$; therefore, $\delta_n$ is not zero everywhere on $\Sigma_g$. Since $H^0(\Sigma_g,L^{2m})$ is finite-dimensional, the sequence $(\delta_n/\|\delta_n\|_{C^0})$, after passing to a subsequence, converges uniformly to a holomorphic section $\delta_{\infty}$ with norm one. We define $S$ to be the zero set of $\delta_\infty$. The zero locus $S$ is finite since $\Sigma_g$ is compact and $\delta_\infty$ is not identically zero.

\medskip
\noindent\textbf{Step 4. Holomorphic branches and their convergence.}
Fix $p \in \Sigma_g \setminus S$ and choose a coordinate disk $V$ around $p$ such that $\overline{V} \cap S = \varnothing$. Since $|\delta_\infty|$ has a positive minimum on $\overline{V}$, uniform convergence of the normalized sections implies that $\delta_n$ is nowhere zero on $V$ for all sufficiently large $n$. We first show that for each sufficiently large $n$, the roots of $P_n$ on $V$ are given by $k$ holomorphic 1-forms. We then prove that these forms converge after passing to a subsequence if necessary.

Fix $n$ sufficiently large such that the root multiplicities are locally constant on $V$, as in Step 3. Let 
\begin{align*} 
C_{n,V} := \{ (q,w) \; | \; q \in V, \; w \in L_q, \; P_n(q)(w) = 0 \}. 
\end{align*} 
In a holomorphic frame of $L$, a root with multiplicity $h$ is a simple root of $\partial_z^{h-1}P_n$. Since its multiplicity doesn't change in nearby points, the implicit function theorem implies that this root depends holomorphically on the point on the base $q$. Therefore, $C_{n,V}$ is locally a union of disjoint graphs, and the projection $(q,w) \mapsto q$ is a covering of $V$.

Since $V$ is a simply connected region, each component is the graph of a holomorphic 1-form on $V$. Let $\alpha_{n,1}, \ldots, \alpha_{n,k}$ denote these forms, counted with multiplicity. Each $\alpha_{n,i}$ has norm at most one. In a fixed holomorphic frame on $V$, their coefficients are uniformly bounded on compact subsets. By Montel's theorem, after passing to a subsequence, all $k$ coefficients converge uniformly on compact subsets of $V$. Then, Cauchy's integral formula implies the convergence of every derivative on smaller disks. Therefore, the forms converge in $C^\infty_{\mathrm{loc}}(V)$ to holomorphic 1-forms. 

Cover $\Sigma_g \setminus S$ by disks $V_1,V_2,\ldots$ as above. Choose a subsequence for $V_1$, then a further subsequence for $V_2$, and continue. Taking the $j$-th term of the $j$-th subsequence gives local smooth convergence on every disk. By Step 2, the limiting forms give $w_\infty$. Taking real parts and pulling them back by $\pi:M \to \Sigma_g$ gives uniform convergence of $v_n/t_n$ to $\pi^*\mathrm{Re}(w_\infty)$ on $M$ and local smooth convergence of the branches away from $S \times S^1$. The limiting branches are harmonic as in Lemma \ref{spectral-lemma}. The limit is nonzero since $w_\infty$ has maximum norm one and a nonzero $(1,0)$-form has nonzero real part.
\end{proof}

\section{Holomorphic sections of  the Taub--NUT bundle}\label{hol-sec-TN}

\begin{definition}[Taub--NUT hyperk\"ahler manifold]\label{Taub-NUT}
Let $k\geq 1$ be an integer. Let $\pi: X_k \to \mathbb{R}^3 \setminus \{0\}$ be the principal $S^1$-bundle with first Chern class $-k$. Let
\begin{align*}
\phi(x) = 1 + \frac{k}{2r}, \qquad r=|x|.
\end{align*}
Let $\xi$ be the generator of the $S^1$-action on $X_k$ with period $2\pi$. Let $\eta$ be an $S^1$-invariant connection 1-form on $X_k$ such that
\begin{align*}
\eta(\xi)=1,\qquad d\eta=\pi^*(*_{\mathbb{R}^3}d\phi).
\end{align*}
The Taub--NUT metric on $X_k$ is given by
\begin{align*}
g^k_{\mathrm{TN}}=\phi^{-1}\eta^2+\phi \pi^*g_{\mathbb{R}^3},
\end{align*}
with symplectic forms 
\begin{align*}
\omega_i = dx_i \wedge \eta + \phi dx_j \wedge dx_k,
\end{align*}
where $(i,j,k)$ are cyclic permutations of $(1,2,3)$ and $(x_1,x_2,x_3)$ are the coordinates on $\mathbb{R}^3$. 
\end{definition}

For $k=1$, after adding the point $O$ over the origin, the resulting manifold $\overline{X}_1$ is diffeomorphic to $\mathbb{R}^4$, and $g^1_{\mathrm{TN}}$ and $\omega_1,\omega_2,\omega_3$ extend smoothly across $O$ to give a complete hyperk\"ahler structure on $\overline{X}_1$. For $k>1$, the metric on $X_k$ does not extend smoothly across the added point.

\begin{lemma}\label{SU(2)-Taub--NUT}
The standard $SO(3)$-action on $\mathbb{R}^3\setminus\{0\}$ lifts to a rotating $SU(2)$-action on $X_k$. More precisely, let $\rho: SU(2)\to SO(3)$ denote the standard double covering and let $\omega_u = \sum_{i=1}^3 u_i \omega_i$ for any $u\in S^2$. Then 
\begin{align*} 
\pi(q\cdot p)=\rho(q)\pi(p),\qquad q^*\omega_u=\omega_{\rho(q)^{-1}u}.
\end{align*} 
The generating vector fields are \begin{align*} \xi_i=\widetilde{R}_i+\frac{kx_i}{2r} \xi, \end{align*} where $\widetilde{R}_i$ is the horizontal lift of $R_i=x_j\partial_{x_\ell}-x_\ell\partial_{x_j}$ for cyclic $(i,j,\ell)$. The action descends to an $SO(3)$-action if and only if $k$ is even.
\end{lemma}

\begin{proof}
This can be shown using Kostant's lifting procedure \cite{kostant2006quantization}
(see also \cite[Chapter 9]{atiyah2014geometry}). The comomentum functions for the rotations $R_i$ are given by
\begin{align*}
\mu_i = -\frac{kx_i}{2r},
\qquad
d\mu_i=\iota_{R_i}(*_{\mathbb{R}^3}d\phi).
\end{align*}
Therefore, the lifted fields are $\widetilde{R}_i-\mu_i\xi$. We can integrate them to get an $SU(2)$-action which preserves $\eta$. Since the action covers rotations on the base, the formula for $\omega_i$ implies $q^*\omega_u=\omega_{\rho(q)^{-1}u}$.

On the positive $x_i$-axis, we have $R_i=0$ and $\xi_i = \frac{k}{2}\xi$. Therefore, a $2\pi$ rotation acts on the fiber by $e^{i\pi k}=(-1)^k$. This rotation represents the central element $-1\in SU(2)$; therefore, the action descends precisely when $k$ is even.
\end{proof}

\subsection{Computing the spaces of holomorphic sections}\label{Computing}

Let $P_{U(1)}$ be a unit circle bundle over the Riemann surface $\Sigma_g$. This is precisely the unit circle bundle $L^{-1}$, where $L$ is the canonical line bundle of $\Sigma_g$. For each choice of complex square root $\kappa$ of $L$, one obtains a spin structure on $\Sigma_g$ as the unit circle bundle $P_{\kappa}$ of $\kappa^{-1}$ and all spin structures arise in this way.

\begin{definition}
For each choice $\kappa$ of square root $\kappa^2 =L$, we define the bundle $X_{\kappa}$ over $\Sigma_g$  as the associated bundle $P_{\kappa} \times_{Spin(2)} \overline{X}_1$.
\end{definition}

\begin{theorem}
\label{Taub--NUT-moduli-spaces}
For each square root $\kappa$ of $L$, the moduli space $\mathcal{M}(\Sigma_g,X_{\kappa})$ is identified biholomorphically with $H^0(\Sigma,\kappa)^{\oplus 2}$. In particular, 

\begin{enumerate}
\item When $g = 0$, $\kappa$ is the unique square root $\mathcal{O}(-1)$ of $L \cong \mathcal{O}(-2)$,
and the moduli space is a single point corresponding to the trivial solution.

\item When $g = 1$, for the trivial square root $\kappa \cong \mathcal{O}$, the moduli space is identified with $\overline{X}_1$. For a nontrivial square root, the moduli space is a single point corresponding to the trivial solution.

\item When $g \geq 2$ the moduli space depends on $\kappa$. For instance it is always nonzero if $\kappa$ is an odd theta characteristic, but there always exists $\kappa$ for which $\mathcal{M}(\Sigma_g,X_{\kappa})=0$. 

\end{enumerate}

\end{theorem}

\begin{proof}
By LeBrun's construction \cite{lebrun1991complete}, the Taub--NUT space $(X^1,I_1)$ is biholomorphic to $\mathbb{C}^2$, with holomorphic coordinates $\zeta_1 = e^{x_1}z_1$ and $\zeta_2 = e^{-x_1}z_2$. Now we compare the circle actions and the associated bundles. By Lemma \ref{SU(2)-Taub--NUT}, the lifted rotation around the $x_1$-axis is independent of the constant term $c$ in $\phi = c + \frac{1}{2r}$. In the flat case $c=0$, this circle acts by scalar multiplication on $(z_1,z_2)$. Since it fixes $x_1$, it acts by the same scalar multiplication on $(\zeta_1,\zeta_2)$ in the Taub--NUT case.

Therefore, LeBrun's biholomorphism identifies the two associated hyperk\"ahler bundles over $\Sigma_g$ for the same spin structure $\kappa$. In particular, their spaces of anti-holomorphic sections agree. As both bundles are identified with $\kappa^{-1} \oplus \kappa^{-1}$, after conjugation, the space of sections is given by
\begin{align*} H^0(\Sigma_g,\kappa)\oplus H^0(\Sigma_g,\kappa). \end{align*}

In genus zero, $\kappa = \mathcal{O}(-1)$ has no nonzero holomorphic sections. 

In genus one, $\kappa$ has a nonzero holomorphic section exactly when it is trivial. 

In genus $g \ge 2$, $h^0(\kappa)$ is odd for an odd theta characteristic, and every curve admits a theta characteristic with $h^0(\kappa)=0$ \cite[Remark 4.4]{beauville2000determinantal}. \end{proof}

\bibliography{references}
\bibliographystyle{alpha}

\vspace{10pt}

\noindent
Center of Mathematical Sciences and Applications (CMSA), Harvard University, Cambridge, MA 02138\\
E-mail address: \href{mailto:saman@cmsa.fas.harvard.edu}{saman@cmsa.fas.harvard.edu}

\vspace{10pt}

\noindent
Department of Mathematics, Harvard University, Cambridge, MA 02138\\
E-mail address: \href{mailto:dsantiagoalvarez@math.harvard.edu}{dsantiagoalvarez@math.harvard.edu}

\end{document}